\documentclass[11pt,a4paper]{article}
\usepackage[T1]{fontenc}
\usepackage[utf8]{inputenc}
\usepackage{lmodern}
\usepackage[margin=28mm]{geometry}
\usepackage{amsmath,amssymb,amsthm}
\usepackage{xcolor,microtype}
\usepackage[hidelinks,hypertexnames=false]{hyperref}
\hypersetup{
  pdftitle={The edge-spectral extremal problem for disjoint odd wheels},
  pdfauthor={Yuantian Yu, Xianya Geng, Shuchao Li},
  pdfkeywords={spectral extremal graphs, disjoint odd wheels, star forests, vertex covers}
}
\newtheorem{theorem}{Theorem}[section]
\newtheorem{conjecture}[theorem]{Conjecture}
\newtheorem{lemma}[theorem]{Lemma}
\newtheorem{corollary}[theorem]{Corollary}
\newtheorem{problem}{Problem}

\allowdisplaybreaks[1]
\begin{document}

\title{The edge-spectral extremal problem for disjoint odd wheels}
\author{%
  Yuantian Yu\textsuperscript{1}, Xianya Geng\textsuperscript{2} and
  Shuchao Li\textsuperscript{3,}\thanks{Shuchao Li is the corresponding
    author (\href{mailto:lscmath@ccnu.edu.cn}{\texttt{lscmath@ccnu.edu.cn}}).}\\[0.7em]
  \small\textsuperscript{1}School of Science, East China University of Technology,\\
  \small Nanchang 330013, China\\[0.55em]
  \small\textsuperscript{2}School of Mathematics and Big Data,\\
  \small Anhui University of Science and Technology, Huainan 232001, China\\[0.55em]
  \small\textsuperscript{3}School of Mathematics and Statistics, and Hubei Key Lab--Math. Sci.,\\
  \small Central China Normal University, Wuhan 430079, China}
\date{}
\maketitle

\begin{abstract}
Let $F$ be the disjoint union of $s\ge2$ odd wheels
$W_{2r_i+1}=K_1\vee C_{2r_i}$, where $s,r_1,\ldots,r_s$ are fixed
integers and $r_i\ge2$. For every sufficiently large $m$, we determine
the unique graph of maximum adjacency spectral radius among all
$F$-free graphs with $m$ edges and no isolated vertices.
The extremal graph depends on $F$ only through its vertex-cover number.
Put $k=\tau(F)-1=\sum_{i=1}^s(r_i+1)-1$ and write
$m=\binom{k}{2}+qk+r$ with $0\le r<k$. The maximizer is
$K_k\vee qK_1$ if $r=0$. If $r>0$, it is obtained from this join
by adding one vertex adjacent to exactly $r$ clique vertices and to
no others. The proof combines edge-spectral stability with a sharp
average-degree bound for graphs avoiding a prescribed star forest.
We further prove that, for every subgraph \(F'\subseteq F\), the graph \(S_{k,m}\) is the unique extremal graph for the corresponding \(F'\)-free problem for all sufficiently large \(m\) if and only if \(\tau(F')=\tau(F)\).
\end{abstract}

\begin{quote}

\end{quote}

\section{Introduction}
All graphs are finite, simple and undirected. Unless explicitly stated otherwise, we adhere to the standard notation and terminology commonly found in graph theory (see, for example, Bollob\'as \cite{r1}, Godsil and Royle \cite{r7}).

Let $G=(V(G),E(G))$ be a graph with vertex set $V(G)$ and edge set $E(G)$, and write $n=|V(G)|$ for its \emph{order} and $m=e(G)=|E(G)|$ for its \emph{size}. The \emph{adjacency matrix} of $G$ is denoted by $A(G)$, and the \emph{spectral radius} of $G$ is denoted by $\lambda(G)$.

As usual, let $P_n$, $C_n$ and $K_n$ be the path, the cycle and the complete graph of order $n$, respectively. Let $G_1$ and $G_2$ be two graphs, and define $G_1\cup G_2$ to be their \emph{disjoint union}. For a positive integer $k$, $kG_1$ denotes the disjoint union of $k$ vertex-disjoint copies of $G_1$. Define $G_1\vee G_2$ to be their \emph{join}, obtained from $G_1\cup G_2$ by adding edges to connect each vertex of $G_1$ with all vertices of $G_2$. {We use $K_0$ for the graph on no vertices and $0K_1$ for the empty union.} The problem of characterizing graphs of given size with maximum spectral radius was initially investigated by Brualdi and Hoffman \cite{r2}, who posed the following conjecture.

\begin{conjecture}[{\cite{r2}}]\label{conjecture1.1}
Let $G$ be a graph of order $n$ and size $m$, where $0\le m\le\binom{n}{2}$. If $m=\binom{a}{2}+b$ with $0\le b<a$, then $\lambda(G)\le\lambda(K_b\vee(K_{a-b}\cup K_1))$. Equality holds if and only if $G\cong(K_b\vee(K_{a-b}\cup K_1))\cup(n-a-1)K_1$ when $a<n$, or $G\cong K_n$ when $a=n$.
\end{conjecture}

Conjecture~\ref{conjecture1.1} was completely resolved by Rowlinson \cite{r17}. Since the extremal graph $(K_b\vee(K_{a-b}\cup K_1))\cup(n-a-1)K_1$ (or $K_n$ when $a=n$) contains a large clique, it contains $F$ as a subgraph for any fixed graph $F$ and any sufficiently large $m$.

Given a family of graphs $\mathcal{F}$, a graph $G$ is said to be $\mathcal{F}$-free if it contains no subgraph isomorphic to any member of $\mathcal{F}$. If $\mathcal{F}$ consists of a single graph $F$, $G$ is referred to as $F$-free. Let $\mathcal{G}(m,\mathcal{F})$ denote the set of $\mathcal{F}$-free graphs of size $m$ having no isolated vertices. {We abbreviate $\mathcal G(m,\{F\})$ to $\mathcal G(m,F)$.} An interesting variation of Conjecture~\ref{conjecture1.1} is the \emph{edge-spectral Tur\'an type problem}, also known as the \emph{Brualdi-Hoffman-Tur\'an type problem}.

\begin{problem}[{edge-spectral Tur\'an type problem}]\label{problem1}
Given a family of graphs $\mathcal{F}$ and a positive integer $m$ {for which $\mathcal G(m,\mathcal F)$ is nonempty}, determine the maximum spectral radius among all graphs in $\mathcal{G}(m,\mathcal{F})$ and identify the corresponding extremal graphs.
\end{problem}

The study of Problem~\ref{problem1} dates back to 1970, when Nosal {\cite{r16}} showed that $\lambda(G)\le\sqrt{m}$ if $G\in\mathcal{G}(m,K_3)$. Nikiforov {\cite{r15}} identified {the complete bipartite graphs as the equality cases}. {Zhai, Lin and Shu {\cite[Theorem~1.4]{r21}} proved that $\lambda(G)\le (1+\sqrt{4m-3})/2$ for $G\in\mathcal G(m,C_5)$ with $m\ge8$ and for $G\in\mathcal G(m,C_6)$ with $m\ge22$. Equality requires odd $m$ and holds precisely for $K_2\vee\frac{m-1}{2}K_1$. } In particular, their conjecture implies the following bound for \(C_{2k+1}\)-free or \(C_{2k+2}\)-free graphs. For $k\ge 2$ and sufficiently large $m$, if $G\in\mathcal{G}(m,C_{2k+1})\cup\mathcal{G}(m,C_{2k+2})$, then $\lambda(G)\leqslant\frac{k-1+\sqrt{4m-k^2+1}}{2}$, with equality holding if and only if $G\cong K_k\vee(\frac{m}{k}-\frac{k-1}{2})K_1$.

For $q\ge p\ge 2$, the \emph{theta graph} $\theta_{1,p,q}$ is obtained by connecting two distinct vertices with three internally disjoint paths of lengths $1,p,q$, respectively. Note that $\mathcal{G}(m,C_{2k+1})\cup\mathcal{G}(m,C_{2k+2})\subseteq\mathcal{G}(m,\theta_{1,2,2k-1})\cup\mathcal{G}(m,\theta_{1,2,2k})$. {Y.T.~Li proposed the following strengthening, as recorded in \cite{r13,r14}.} {For $k\ge 2$} and sufficiently large $m$, if $G\in\mathcal{G}(m,\theta_{1,2,2k-1})\cup\mathcal{G}(m,\theta_{1,2,2k})$, then $\lambda(G)\leqslant\frac{k-1+\sqrt{4m-k^2+1}}{2}$, with equality holding if and only if $G\cong K_k\vee(\frac{m}{k}-\frac{k-1}{2})K_1$. Sun, Li and Wei {\cite{r18}} solved Y.T. Li's conjecture for $k=2$. Li, Zhai and Shu \cite{r10} settled the conjecture for $k\ge 3$. Note that the extremal graph $K_k\vee(\frac{m}{k}-\frac{k-1}{2})K_1$ in Y.T. Li's conjecture is well-defined only when $m-\binom{k}{2}\equiv 0\pmod{k}$. Liu et al.\ \cite{r13} showed that for $k\ge 3$, $1\le {r}<k$ and $m\ge 144k^4$ with $m-\binom{k}{2}\equiv {r}\pmod{k}$, $K_{{r}}\vee((K_{k-{r}}\vee(\frac{m-{r}}{k}-\frac{k-1}{2})K_1)\cup K_1)$ is the unique graph in $\mathcal{G}(m,\theta_{1,2,2k-1})\cup\mathcal{G}(m,\theta_{1,2,2k})$ attaining the maximum spectral radius. For a systematic account of the research progress in this area, we refer the reader to {the survey} {\cite{r20}}.

For $t\ge 3$, the \emph{fan graph} $F_t$ is defined as $F_t=K_1\vee P_{t-1}$, and the \emph{wheel graph} $W_{t+1}$ is defined as $W_{t+1}=K_1\vee C_t$. Yu, Li and Peng {\cite{r19}} posed the following conjectures.

\begin{conjecture}[{\cite{r19}}]\label{conjecture1.2}
Let $k\ge 2$ be fixed and $m$ be sufficiently large. If $G\in\mathcal{G}(m,F_{2k+1})$ or $G\in\mathcal{G}(m,F_{2k+2})$, then $\lambda(G)\le\frac{k-1+\sqrt{4m-k^2+1}}{2}$. Equality holds if and only if $G\cong K_k\vee(\frac{m}{k}-\frac{k-1}{2})K_1$.
\end{conjecture}

\begin{conjecture}[{\cite{r19}}]\label{conjecture1.3}
Let $k\ge 2$ be fixed and $m$ be sufficiently large. If $G\in\mathcal{G}(m,W_{2k+1})$, then $\lambda(G)\le\frac{k-1+\sqrt{4m-k^2+1}}{2}$. Equality holds if and only if $G\cong K_k\vee(\frac{m}{k}-\frac{k-1}{2})K_1$.
\end{conjecture}

{For $k=2$, Zhang and Wang {\cite{r22}} and Yu, Li and Peng {\cite{r19}} proved the $F_5$ case, and Gao and Li \cite{r6} proved the $F_6$ case. Li, Zhao and Zou \cite{r9} proved Conjecture~\ref{conjecture1.2} for $k\ge3$.} Recently, Gao, Li and Yu \cite{r06} extended Li-Zhao-Zou theorem, solved the edge-spectral Tur\'an type problem for the disjoint union of fan graphs.

Recently, Fang, Zhai and Zhang \cite{r5} focused on Conjecture~\ref{conjecture1.3}. They proved Conjecture~\ref{conjecture1.3} for $k\ge 3$ and disproved Conjecture~\ref{conjecture1.3} for $k=2$.

\begin{theorem}[{\cite{r5}}]\label{theorem1.4}
Let $k\ge 3$ be fixed and $m$ be sufficiently large. If $G\in\mathcal{G}(m,W_{2k+1})$, then $\lambda(G)\le\frac{k-1+\sqrt{4m-k^2+1}}{2}$. Equality holds if and only if $G\cong K_k\vee(\frac{m}{k}-\frac{k-1}{2})K_1$.
\end{theorem}

Note that the extremal graph $K_k\vee(\frac{m}{k}-\frac{k-1}{2})K_1$ is well defined only when $m-\binom{k}{2}\equiv 0\pmod{k}$. Fix integers $m,k$ with $k\ge 2$ and $m\ge\frac{k(k+1)}{2}$, write $m=\binom{k}{2}+qk+r$ with $0\le r\le k-1$, and define $S_{k,m}$ to be the graph $K_k\vee qK_1$ when $r=0$, and the graph obtained from $K_k\vee qK_1$ by adding a vertex $z$ and joining it to exactly $r$ vertices of the $K_k$ when $1\le r\le k-1$. Chen, Gao and Li \cite{r3} extended Theorem~\ref{theorem1.4} by showing the following, {which also settles the corresponding nonzero-residue conjecture discussed by Yu, Zhang and Zhang {\cite{r20}} for $k\ge3$}.

\begin{theorem}[{\cite{r3}}]\label{theorem1.5}
Let $k\ge 3$ be fixed and $m$ be sufficiently large with $m-\frac{k(k-1)}{2}\equiv r\pmod{k}$ and $1\le r\le k-1$. {If $G\in\mathcal{G}(m,W_{2k+1})$ is connected,} then $\lambda(G)\le\lambda(S_{k,m})$. Equality holds if and only if $G\cong S_{k,m}$.
\end{theorem}
{The same conclusion holds in Theorem~\ref{theorem1.5} without a connectivity assumption. For a disconnected $G$, take a component $G'$ with $\lambda(G')=\lambda(G)$ and attach $m-e(G')>0$ new leaves to one vertex of $G'$. The resulting connected graph has $m$ edges and is $W_{2k+1}$-free, since every vertex in a wheel has degree at least three. It contains $G'$ as a proper subgraph, so its spectral radius strictly exceeds $\lambda(G')$ by the Perron--Frobenius theorem. Theorem~\ref{theorem1.5} therefore gives strict inequality for $G$.}

Motivated by Theorems~\ref{theorem1.4} and~\ref{theorem1.5}, in this paper we consider the edge-spectral Tur\'an type problem for the disjoint union of odd wheel graphs. {For graphs of fixed order, Luo, Ni and Dong {\cite{r23}} obtained a structural description of the spectral maximizers for $tW_{2p+1}$ when $p\ge3$, $p\notin\{4,5\}$ and the order is sufficiently large. In the ordinary Tur\'an problem, Xiao and Zamora {\cite{r24}} determined the extremal graphs for $tW_{2p+1}$ with $t\ge2$, $p\ge3$ and sufficiently large order and proposed a conjecture for wheels of different orders. Zhang {\cite{r25}} settled that conjecture.} We now state our main result.

\begin{theorem}\label{theorem1.6}
Let $s\ge 2$ be a fixed integer, and let $r_1,r_2,\ldots,r_s\ge 2$ be fixed integers with $k:=\sum_{i=1}^s(r_i+1)-1$. For sufficiently large $m$, if $G\in\mathcal{G}(m,\bigcup_{i=1}^s W_{2r_i+1})$, then $\lambda(G)\le\lambda(S_{k,m})$. Equality holds if and only if $G\cong S_{k,m}$.
\end{theorem}

The wheel orders in Theorem~\ref{theorem1.6} may coincide, and any
number of the wheels may be copies of $W_5$. For example, forbidding
$W_5\cup W_9$ and forbidding $2W_7$ both give the unique extremal
graph $S_{7,m}$ for every sufficiently large $m$. In both cases the
forbidden graph has vertex-cover number eight. More generally,
Lemma~\ref{lemma3.1} shows that the parameter $k$ is one less than
the vertex-cover number of the forbidden graph.

A graph may contain many copies of each prescribed wheel without
containing them on pairwise disjoint vertex sets. To handle this
obstruction, we look for disjoint stars $K_{1,r_i}$ whose vertices
have enough common neighbors to complete the wheels simultaneously.
The key combinatorial step is Lemma~\ref{lemma2.8}. It bounds the average
degree of a graph avoiding the resulting star forest and characterizes
the unique equality graph. In the spectral argument, this equality
case determines the clique of order $k$ in $S_{k,m}$.

\noindent\textbf{Organization.}
We finish this section with notation and definitions.
Section~\ref{s2} gives the spectral preliminaries and proves the
star-forest bound. Section~\ref{s3} proves Theorem~\ref{theorem1.6}.
In Section~\ref{s4} we characterize the subgraphs of the forbidden
graph that retain the same maximizer and apply the criterion to
disjoint unions of cycles, theta graphs, friendship graphs and fans.

\noindent\textbf{Some notation and definitions.} Let $G$ be a graph. Two vertices $u$ and $v$ in $G$ are said to be \emph{adjacent} (or {\emph{neighbors}}) if they are joined by an edge, denoted by $u\sim v$. $N_G(v)$ denotes the set of {neighbors} of $v$ in $G$, and $d_G(v)=|N_G(v)|$ is the \emph{degree} of $v$ in $G$. We drop the subscript when the graph is clear. The largest degree of $G$ is denoted by $\Delta(G)$. A vertex of degree 1 is called a \emph{leaf}. The \emph{chromatic number} $\chi(G)$ of a graph $G$ is defined as the minimum number $k$ for which the vertices of $G$ can be properly colored using $k$ colors. The \emph{vertex-cover number} of a graph $G$, denoted by $\tau(G)$, is the minimum number of vertices in a set that meets every edge of $G$.

For a vertex subset $V_1\subseteq V(G)$, $G[V_1]$ denotes the subgraph of $G$ induced by $V_1$, and we write $E(V_1):=E(G[V_1])$, $e(V_1):=|E(V_1)|$. For two disjoint vertex subsets $V_1,V_2\subseteq V(G)$, $E(V_1,V_2)$ denotes the set of edges with one endpoint in $V_1$ and the other in $V_2$, and we write $e(V_1,V_2):=|E(V_1,V_2)|$. For $v\in V(G)$ we write $N_{V_1}(v):=N_G(v)\cap V_1$ and $d_{V_1}(v):=|N_{V_1}(v)|$. {With the ambient graph understood, $\Delta(V_1)$ means $\Delta(G[V_1])$, with value zero for $V_1=\varnothing$.}

As usual, for two positive integers $a$ and $b$, let $K_{a,b}$ be the complete bipartite graph with parts of sizes $a$ and $b$, respectively. For two disjoint vertex sets $A$ and $B$, write $K_{A,B}$ for the complete bipartite graph on the parts $A$ and $B$. $K_{1,b}$ is called a star on $b+1$ vertices, and the unique vertex in the part of size 1 is called the \emph{center} of $K_{1,b}$ when $b\ge 2$. For a wheel graph $W_{r+1}$ with $r\ge 4$, the vertex of degree $r$ is called the \emph{hub} of $W_{r+1}$, and the vertices of degree 3 are called {its \emph{rim vertices}. The cycle they induce in the wheel is its \emph{rim}}.

Let $G$ be a graph of order $n$. The \emph{adjacency matrix} $A(G)$ of $G$ is the $n\times n$ 0-1 matrix indexed by $V(G)$ with $A(G)_{uv}=1$ if and only if $uv\in E(G)$. Since $A(G)$ is real and symmetric, its eigenvalues are real. We denote the {maximum of their absolute values by $\lambda(G)$}, called the \emph{spectral radius} of $G$. By the Perron--Frobenius theorem, $\lambda(G)$ is the largest eigenvalue of $A(G)$ and admits nonnegative eigenvectors, called the Perron vectors of $G$. When $G$ is connected, $A(G)$ is irreducible and nonnegative, so $\lambda(G)$ is a simple eigenvalue, and the Perron vector of $G$ is positive and unique up to positive scaling.

Given a vector $\mathbf{x}\in\mathbb{R}^n$, write $\|\mathbf{x}\|$ for its Euclidean length. Then we call $\mathbf{x}$ a unit vector if $\|\mathbf{x}\|=1$. The all-ones vector $\mathbf{1}\in\mathbb{R}^n$ is the vector all of whose entries equal 1. Given a graph vector $\mathbf{x}$ (indexed by the vertices of $G$) and a subset $V\subseteq V(G)$, denote by $\mathbf{x}_V$ the restriction of $\mathbf{x}$ to $V$. For any real matrix $M\in\mathbb{R}^{n\times n}$, its \emph{spectral norm} is $\|M\|=\max_{\|\mathbf{x}\|=1}\|M\mathbf{x}\|=\sqrt{\lambda_{\max}(M^{\mathsf T}M)}$. For a real symmetric matrix, this equals the maximum absolute value of its eigenvalues. Now for a graph $G$, it holds that $\|A(G)\|=\lambda(G)$. The \emph{Frobenius norm} is defined by $\|M\|_F=\sqrt{\sum_{i,j}|M_{ij}|^2}$. {Since $M^{\mathsf T}M$ is positive semidefinite, $\|M\|^2=\lambda_{\max}(M^{\mathsf T}M)\le\operatorname{tr}(M^{\mathsf T}M)=\|M\|_F^2$. See \cite{r8} for the matrix norm conventions.}

\section{Preliminaries}\label{s2}

\begin{lemma}[{\cite{r21,r13}}]\label{lemma2.1}
Let $k\ge3$ {be fixed} and {let} $m$ be sufficiently large. Write $m=\frac{k(k-1)}{2}+qk+r$ with $0\le r\le k-1$.
\begin{enumerate}
\item[\normalfont (i)] If $r=0$, then $\lambda(S_{k,m})=\frac{k-1+\sqrt{4m-k^2+1}}{2}$.
\item[\normalfont (ii)] If $1\le r\le k-1$, then $\lambda(S_{k,m})>\frac{k-1+\sqrt{4m-k^2-k+1}}{2}>\sqrt m$.
\end{enumerate}
\end{lemma}

\begin{lemma}[{\cite{r3}}]\label{lemma2.2}
Let $k\ge3$ {be fixed} and {let} $m$ be sufficiently large. Write $m=\frac{k(k-1)}{2}+qk+r$ with $0\le r\le k-1$. If $1\le r\le k-1$, then $\lambda(S_{k,m})$ is the largest zero of
\[
 F_{k,q,r}(x):=x(x+1)\bigl(x^2-(k-1)x-kq-r\bigr)+r(k-r)(x+q).
\]
In particular,
\[
 \lambda(S_{k,m})=\sqrt m+\frac{k-1}{2}
 -\left(\frac{k^2-1}{8}+\frac{r(k-r)}{2k}\right)m^{-1/2}+O_k(m^{-1}).
\]
\end{lemma}

For two labeled graphs $G$ and $H$, take $V(G)\cup V(H)$ as the common vertex set, adding isolated vertices where necessary. Define the \emph{edit distance} between $G$ and $H$ as
\[
 d(G,H):=|E(G)\setminus E(H)|+|E(H)\setminus E(G)|.
\]
Li, Liu and Zhang \cite{r11} showed the following edge-spectral stability result.

\begin{theorem}[{Edge-spectral stability, \cite{r11}}]\label{theorem2.3}
Let $F$ be a fixed graph with $\chi(F)=3$. For sufficiently large $m$, if $G$ is an $F$-free graph with $m$ edges, then one has $\lambda(G)^2\le(1+o(1))m$. If, in addition, $\lambda(G)^2\ge(1-o(1))m$, then there are disjoint sets $A,B\subseteq V(G)$ such that $d(G,K_{A,B})=o(m)$.
\end{theorem}

For a graph $G'$ with at least one edge, define
\[
 \Phi(G'):=\frac{\lambda(G')}{\sqrt{e(G')}}.
\]
Then ${\lambda(G')^2}\le\operatorname{tr}(A(G')^2)=2e(G')$ yields $\Phi(G')\le\sqrt2$.

Fix $0<\varepsilon<10^{-3}$ and a positive integer $t$. {We use the congruence-preserving version \cite{r3} of the dense-core method of Fang, Lin and Zhai \cite{r4}. An edge-induced graph has as its vertices precisely the endpoints of its selected edges. A} proper edge-induced subgraph $H\subsetneq G'$ is called $(\varepsilon,t)$-\emph{dense} in $G'$ if
\[
 \begin{aligned}
 &(1-\varepsilon)e(G')<e(H)<e(G'),\qquad t\mid\bigl(e(G')-e(H)\bigr),\\[2pt]
 &\Phi(H)-\Phi(G')\ge\frac{\varepsilon(e(G')-e(H))}{2e(G')}.
 \end{aligned}
\]
An $(\varepsilon,t)$-\emph{core} is a graph with no proper $(\varepsilon,t)$-dense subgraph and no isolated vertex.

\begin{lemma}[{\cite[Lemmas~3.6 and 3.7]{r3}}]\label{lemma2.4}
Let $H$ be an $(\varepsilon,t)$-core of size $h$ with $h$ sufficiently large. If $\lambda(H)\ge\sqrt h$ with unit Perron vector $\mathbf{x}$, then there are at most $t-1$ {\emph{light edges}, that is, edges $uv$ satisfying}
\[
 x_u x_v\le\frac{1-4\varepsilon}{4\sqrt h}.
\]
Every vertex $v\in V(H)$ with $d_H(v)\le\varepsilon h/8$ satisfies
\[
 2h x_v^2\ge(1-20\varepsilon)d_H(v)-8t.
\]
\end{lemma}

\begin{lemma}\label{lemma2.5}
Let $k\ge3$ {be fixed} and {let} $m,m'$ be sufficiently large with $m\ge m'$. If $m\equiv m'\pmod k$, then
\[
 \left|\frac{\lambda(S_{k,m'})}{\sqrt{m'}}-\frac{\lambda(S_{k,m})}{\sqrt m}\right|
 \le \frac{(m-m')k}{4{m'}^{3/2}}.
\]
\end{lemma}

\begin{proof}
Write $m=\frac{k(k-1)}{2}+qk+r$ and $m'=\frac{k(k-1)}{2}+q'k+r$, where $0\le r\le k-1$. If $r=0$, then consider the real function $f(t)=\frac{k-1+\sqrt{4t-k^2+1}}{2\sqrt t}$ with $m'\le t\le m$. The derivative of $f(t)$ is
\[
 f'(t)=-\frac{k-1}{4t^{3/2}}+
 \frac{k^2-1}{4t^2\sqrt{4-\frac{k^2-1}{t}}}
 =-\frac{k-1}{4t^{3/2}}+O_k(t^{-2}).
\]
By Lemma~\ref{lemma2.1} and the Lagrange Mean Value Theorem, we obtain
\[
 \left|\frac{\lambda(S_{k,m'})}{\sqrt{m'}}-\frac{\lambda(S_{k,m})}{\sqrt m}\right|
 =|f(m')-f(m)|\le\frac{(m-m')k}{4{m'}^{3/2}}.
\]
If $1\le r\le k-1$, then by {the expansion in Lemma~\ref{lemma2.2}}, $\lambda(S_{k,m})=\sqrt m+(k-1)/2+O_k(m^{-1/2})$, so ${\lambda(S_{k,m})^2}-(k-1)\lambda(S_{k,m})=m+O_k(1)$. Since $kq=m-\frac{k(k-1)}{2}-r$, it follows that
\[
 \frac{\lambda(S_{k,m})+q}{\lambda(S_{k,m})(\lambda(S_{k,m})+1)}
 =\frac1k+\frac{kq-{\lambda(S_{k,m})^2}+(k-1)\lambda(S_{k,m})}{k\lambda(S_{k,m})(\lambda(S_{k,m})+1)}
 =\frac1k+O_k(m^{-1}).
\]
Substituting this estimate into the characteristic equation in Lemma~\ref{lemma2.2} and completing the square gives
\[
 \left(\lambda(S_{k,m})-\frac{k-1}{2}\right)^2
 =m-\frac{k^2-1}{4}-\frac{r(k-r)}{k}+O_k(m^{-1}).
\]
Dividing by $m$ and taking the positive square root yields
\[
 \frac{\lambda(S_{k,m})}{\sqrt m}
 =1+\frac{k-1}{2\sqrt m}
 -\left(\frac{k^2-1}{8}+\frac{r(k-r)}{2k}\right)\frac1m
 +O_k(m^{-2}).
\]
The same expansion holds at $m'$. If $m=m'$, the claim is immediate. Otherwise $m-m'\ge1$, so the two remainder terms together are $O_k((m-m')/{m'}^2)$. Using
\[
 \frac{1}{\sqrt{m'}}-\frac{1}{\sqrt m}
 =\frac{m-m'}{\sqrt{mm'}(\sqrt m+\sqrt{m'})}
 \le\frac{m-m'}{2{m'}^{3/2}},\qquad
 \frac1{m'}-\frac1m=\frac{m-m'}{mm'},
\]
we obtain, for sufficiently large $m'$,
\[
 \begin{aligned}
 \left|\frac{\lambda(S_{k,m'})}{\sqrt{m'}}-\frac{\lambda(S_{k,m})}{\sqrt m}\right|
 &\le (m-m')\left(\frac{k-1}{4{m'}^{3/2}}+O_k({m'}^{-2})\right)
 \le\frac{(m-m')k}{4{m'}^{3/2}}.
 \end{aligned}\qedhere
\]
\end{proof}

\begin{lemma}\label{lemma2.6}
Let $G$ be a graph containing $K_{1,t}$ as a subgraph, where $t\ge2$ and $c$ is the center of this star. If the vertices of $K_{1,t}$ have $t$ common neighbors $v_1,v_2,\dots,v_t$ in $G$, then $G[V(K_{1,t})\cup\{v_1,v_2,\dots,v_t\}]$ contains a $W_{2t+1}$ with hub $c$.
\end{lemma}

\begin{proof}
Let $u_1,u_2,\dots,u_t$ be the leaves of $K_{1,t}$. As $v_1,v_2,\dots,v_t$ are common neighbors of $V(K_{1,t})$, the sequence
\[
 u_1v_1u_2v_2\cdots u_tv_tu_1
\]
is a cycle of length $2t$, all of whose vertices are adjacent to $c$. Therefore, $G[V(K_{1,t})\cup\{v_1,v_2,\dots,v_t\}]$ contains a $W_{2t+1}$ with hub $c$.
\end{proof}

\begin{lemma}[{cf.~\cite[Lemma~3.25]{r3}}]\label{lemma2.7}
Let $t,n$ be positive integers, and let $d_1,d_2,\dots,d_t\le n$ be nonnegative integers with $\sum_{i=1}^t d_i\equiv r\pmod n$ for some integer $0\le r\le n-1$. Then
\[
 \sum_{i=1}^t d_i(n-d_i)\ge r(n-r).
\]
Equality holds precisely when at most one of $d_1,d_2,\dots,d_t$ lies in $\{1,2,\dots,n-1\}$.
\end{lemma}

\begin{proof}
{Put $f(d)=d(n-d)$. If two entries $i,j$ satisfy $1\le i\le j\le n-1$, replace them by $i-1,j+1$. Their sum is preserved and
\[
 f(i)+f(j)-f(i-1)-f(j+1)=2(j-i+1)>0 .
\]
Each transfer strictly decreases the nonnegative integer $\sum_{\ell=1}^t f(d_\ell)$, so the process terminates with at most one entry strictly between $0$ and $n$. If such an entry remains, it equals $r$ by the congruence. Otherwise $r=0$. The terminal sum is $r(n-r)$, and equality holds precisely when no transfer was possible initially.}
\end{proof}

Lemma~\ref{lemma2.6} explains why a star forest appears in the proof of
Theorem~\ref{theorem1.6}. If the stars have enough common neighbors
outside the forest, we can choose disjoint sets of these neighbors and
extend the stars simultaneously to the prescribed wheels. We therefore
need to know how large the average degree of a graph avoiding the star
forest can be. Xiao and Zamora~\cite{r24} used star forests to construct
disjoint wheels. Lidick\'y, Liu and Palmer~\cite[Theorem~3]{r12}
determined the Tur\'an number of a fixed star forest for all sufficiently
large orders. The next lemma gives an average-degree bound valid for every order and shows that \(K_k\) is the unique \(T\)-free graph of average degree \(k-1\).

\begin{lemma}\label{lemma2.8}
Let $s\ge2$ and $r_1,\ldots,r_s\ge2$ be integers, and put
\[
 T=\bigcup_{i=1}^s K_{1,r_i},\qquad k=|V(T)|-1=\sum_{i=1}^s(r_i+1)-1.
\]
If {$G'$} is a $T$-free graph on $n\ge1$ vertices, then
\[
 \frac{2e(G')}{n}\le \min\left\{n-1,\ k-2+\frac{k}{n}\right\}\le k-1.
\]
The average degree {of $G'$} is $k-1$ if and only if $G'\cong K_k$.
{Moreover}, if $G'\not\cong K_k$, then
\[
 \frac{2e(G')}{n}\le k-1-\frac{1}{k+1}.
\]
\end{lemma}

\begin{proof}
We first prove that a graph with at least $k+1$ vertices of degree at
least $k-1$ contains $T$. {Let $G^\ast$ be such a graph. { Mark $k+1$ vertices of degree at least
$k-1$ in $G^\ast$ and denote their set by $X$.} Order the stars in $T$ as $K_{1,r_1},\dots,K_{1,r_s}$, and put $q_0=0$ and $q_i=\sum_{j=1}^i(r_j+1)$ for $1\le i\le s$. We claim that we can embed the first $s-2$ stars { disjointly in} $G^\ast$.
{ If $s=2$, this step is vacuous. Now we consider $s\ge 3.$ For $1\le i\le s-2$, assume that
the first $i-1$ stars have been embedded disjointly in $G^\ast$.
Let $G_i$ be the graph obtained from $G^\ast$ by deleting their $q_{i-1}$ vertices.}}
{ The number of unused marked vertices satisfies}
\[
 { |X\cap V(G_i)|\ge{}} k+1-q_{i-1}=\sum_{j=i}^s(r_j+1){ {}>0.}
\]
{ Choose any $u_i\in X\cap V(G_i)$ as the center of a copy of
$K_{1,r_i}$. At most $q_{i-1}$ of its neighbors in $G^\ast$ have been
deleted, so}
\[
 { d_{G_i}(u_i)\ge d_{G^\ast}(u_i)-q_{i-1}\ge{}} k-1-q_{i-1}=r_i-1+\sum_{j=i+1}^s(r_j+1)\ge r_i.
\]
{Choose $r_i$ remaining neighbors of $u_i$ as leaves. They together with $u_i$ give a copy of $K_{1,r_i}$ disjoint from all earlier embedded stars. This proves the claim by induction.

After the first $s-2$ stars have been embedded { disjointly in} $G^\ast$, exactly $q_{s-2}=k+1-(r_{s-1}+r_s+2)$ vertices have been used. The remaining graph $G'':=G^\ast-\bigcup_{i=1}^{s-2}V(K_{1,r_i})$ has at least $k+1-q_{s-2}=r_{s-1}+r_s+2$ { marked vertices, each of degree at least} $k-1-q_{s-2}=r_{s-1}+r_s$ { in $G''$. If the remaining marked vertices form a clique, choose two disjoint subsets of respective sizes $r_{s-1}+1$ and $r_s+1$ and take a spanning star in each.} Otherwise, choose two nonadjacent { marked} vertices $u_{s-1}$ and $u_s$ of degree at least $r_{s-1}+r_s$ in $V(G'')$ as the centers of the stars $K_{1,r_{s-1}}$ and $K_{1,r_s}$, respectively. Choose $r_{s-1}$ neighbors of $u_{s-1}$ in $G''$ as the leaves of $K_{1,r_{s-1}}$. The center $u_s$ still has at least $r_{s-1}+r_s-r_{s-1}=r_s$ neighbors in $G''-V(K_{1,r_{s-1}})$, since $u_{s-1}$ is not its neighbor. This finds a copy of $T$ in $G^\ast$.}

{We now prove the bounds on the average degree of $G'$. The trivial bound $e(G')\le n(n-1)/2$ gives $2e(G')/n\le n-1.$} We establish $2e(G')\le(k-2)n+k$ by induction on $s$, starting
with $s=2$. If $\Delta(G')\le k-1$, then the claim above shows that at most $k$ vertices have degree $k-1$. { Every}
other vertex therefore has degree at most $k-2$. Summing the degrees gives
\[
 2e(G')\le (k-2)n+\bigl|\{v\in V(G'):d_{G'}(v)=k-1\}\bigr|
          \le (k-2)n+k.
\]

{If $\Delta(G')\ge k,$ then choose a vertex $v\in V(G')$ with $d_{G'}(v)\ge k$. Let $T'$ be a forest obtained from $T$ by removing one star with $R=\max_i r_i$ leaves. We claim that $G'-v$ is $T'$-free. Otherwise,} a copy of $T'$ in $G'-v$ would use $k-R$ vertices and leave at least $k-(k-R)=R$ neighbors of $v$ unused. These neighbors and $v$ would supply the missing star, {and hence give a copy of $T$ in $G'$, a contradiction.}

Put $k'=|V(T')|-1=k-R-1$. If $s=2$, then $T'=K_{1,k'}$,
and so $\Delta(G'-v)\le k'-1$. If $s\ge3$, then { $n-1\ge d_{G'}(v)\ge k>k'$, so} the induction hypothesis
applied to $T'$ { implies that
\[
 \frac{2e(G'-v)}{n-1}\le k'-2+\frac{k'}{n-1}\le k'-1.
\]}%
Thus in either case,
\[
 \begin{aligned}
 2e(G')&=2e(G'-v)+2d_{G'}(v)\\
      &\le (k'-1)(n-1)+2(n-1)
       =(k-R)(n-1)\le (k-2)(n-1),
 \end{aligned}
\]
where we used $R\ge2$. This proves the required bound in both cases.

For $n<k$, the bound $2e(G')/n\le n-1$ gives $2e(G')/n\le k-2$, whereas for $n>k$ we have
\[
 2e(G')/n\le k-2+\frac{k}{n}
   =k-1-\frac{n-k}{n}\le k-1-\frac1{k+1}.
\]
For $n=k$, the complete graph $K_k$ is $T$-free because $|V(T)|=k+1$. {Hence, $G'\cong K_k$ gives $2e(G')/k=k-1$, and $G'\ncong K_k$ gives $e(G')\le k(k-1)/2-1$ and so $2e(G')/k\le k-1-2/k$.} This proves the gap and the equality statement.
{ Taking $G'=K_k$ also shows that the additive constant $k$ in
$2e(G')\le(k-2)n+k$ is best possible.}
\end{proof}

\section[Proof of Theorem 1.6]{Proof of Theorem~\ref{theorem1.6}}\label{s3}

In this section, fix $s\geq 2$ and $r_1,r_2,\ldots,r_s\geq 2$ with $k:=\sum_{i=1}^s(r_i+1)-1$. Write $R=\max_i r_i$, and put
\[
 F=\bigcup_{i=1}^s W_{2r_i+1},\qquad T=\bigcup_{i=1}^s K_{1,r_i}.
\]
Let $m$ be sufficiently large, take $G\in\mathcal{G}(m,F)$ with maximum spectral radius, {and write $\lambda=\lambda(G)$}. {Such a maximizer exists because a matching with $m$ edges is $F$-free and an isolate-free graph with $m$ edges has at most $2m$ vertices. All asymptotics in this section are for $m\to\infty$ with the wheel orders fixed. Each wheel contains a triangle and admits a $3$-coloring by alternating two colors around its rim and giving the hub the third color. Hence $\chi(F)=3$.}

We extract a core of size $h\equiv m\pmod k$ and approximate it by a
complete bipartite graph. Lemma~\ref{lemma2.8} first rules out an
unbounded smaller part in the highly unbalanced case
(Lemma~\ref{lemma3.12}). Its uniform gap then forces this part to
induce $K_k$ (Lemma~\ref{lemma3.13}). Finally, the residue of $m$
determines the edges outside the clique.

\begin{lemma}\label{lemma3.1}
The graph $S_{k,m}$ is $F$-free, and so $\lambda\geq\lambda(S_{k,m})$.
\end{lemma}
\begin{proof}
{A vertex cover of $W_{2r_i+1}$ that contains the hub needs at least $r_i$ rim vertices, and the hub together with alternate rim vertices attains this bound. A cover omitting the hub contains all $2r_i$ rim vertices. Thus $\tau(W_{2r_i+1})=r_i+1$. Additivity on disjoint unions gives $\tau(F)=k+1$. The distinguished $k$-clique covers every edge of $S_{k,m}$, so each subgraph of $S_{k,m}$ has a cover of size at most $k$. This proves $F$-freeness and hence the spectral lower bound by extremality.}
\end{proof}

\begin{lemma}\label{lemma3.2}
For {each fixed} $0<\varepsilon<10^{-3}$, the graph $G$ contains an $(\varepsilon,k)$-core $H$ such that, with $h=e(H)$,
\[
 h=(1-o(1))m,\qquad h\equiv m\pmod{k},\qquad \lambda(H)\geq\lambda(S_{k,h}).
\]
If $H\neq G$, then $\lambda(H)>\lambda(S_{k,h})$.
\end{lemma}
\begin{proof}

Starting with $G_0=G$, whenever $G_i$ is not an $(\varepsilon,k)$-core, choose a proper $(\varepsilon,k)$-dense subgraph $G_{i+1}$. The process terminates at an $(\varepsilon,k)$-core $H=G_t$. For $0\leq i\leq t$, put $m_i=e(G_i)$, and for $0\leq i<t$ put $d_i=m_i-m_{i+1}$. Then every $d_i$ is divisible by $k$, hence $h\equiv m\pmod{k}$. Summing the defining inequalities gives
\begin{equation}
 \Phi(H)-\Phi(G)\geq\frac{\varepsilon}{2}\sum_{i=0}^{t-1}\frac{d_i}{m_i}.\label{eq:core-gain}
\end{equation}
Since $0<d_i/m_i<\varepsilon$ and
\(
  -\log(1-x)=\int_0^x\frac{dt}{1-t}
  \leq\frac{x}{1-\varepsilon}
\)
for every $x\in[0,\varepsilon]$, we obtain
\[
\begin{aligned}
 \Phi(H)-\Phi(G)&\geq\frac{\varepsilon}{2}\sum_{i=0}^{t-1}\frac{d_i}{m_i}
 \geq-\frac{(1-\varepsilon)\varepsilon}{2}\sum_{i=0}^{t-1}\log\left(1-\frac{d_i}{m_i}\right)\\
 &=-\frac{(1-\varepsilon)\varepsilon}{2}\sum_{i=0}^{t-1}\log\frac{m_{i+1}}{m_i}
 =\frac{(1-\varepsilon)\varepsilon}{2}\log\frac{m}{h}.
\end{aligned}
\]
We have $\Phi(H)\le\sqrt{2}$, while Lemmas~\ref{lemma2.1},
\ref{lemma2.2} and~\ref{lemma3.1} give
$\Phi(G)\ge\lambda(S_{k,m})/\sqrt m=1+o(1)$.
The logarithmic bound therefore yields $h\ge c_\varepsilon m$
for some $c_\varepsilon>0$.

Theorem~\ref{theorem2.3} now gives $\Phi(H)\leq 1+o(1)$.
{ Since $m_i\le m$ and $\sum_{i=0}^{t-1}d_i=m-h$, \eqref{eq:core-gain} yields
\[
 0\le\frac{\varepsilon(m-h)}{2m}\le\Phi(H)-\Phi(G)=o(1).
\]}%
Hence, $h={(1-o(1))m}$.

Now by Lemma~\ref{lemma2.5}, we obtain
\[
 \left|\frac{\lambda(S_{k,h})}{\sqrt h}-\frac{\lambda(S_{k,m})}{\sqrt m}\right|
 \leq \frac{(m-h)k}{4h^{3/2}}\leq\frac{(m-h)k}{m^{3/2}}.
\]
{ Combining the two estimates and using} $\lambda\geq\lambda(S_{k,m})$, we deduce
\[
\begin{aligned}
 \frac{\lambda(H)-\lambda(S_{k,h})}{\sqrt h}
 &=\Phi(H)-\frac{\lambda(S_{k,h})}{\sqrt h}\\
 &=\left(\Phi(G)-\frac{\lambda(S_{k,m})}{\sqrt m}\right)+(\Phi(H)-\Phi(G))
 -\left(\frac{\lambda(S_{k,h})}{\sqrt h}-\frac{\lambda(S_{k,m})}{\sqrt m}\right)\\
 &\geq(m-h)\left(\frac{\varepsilon}{2m}-\frac{k}{m^{3/2}}\right).
\end{aligned}
\]
As $m$ is sufficiently large, $\lambda(H)\geq\lambda(S_{k,h})$, with strict inequality if $H\ne G$.
\end{proof}

In the following, fix $\eta=1/[200(k+1)]$ and $\varepsilon=\eta/200$. Let \(H\) be the \((\varepsilon,k)\)-core supplied by Lemma~\ref{lemma3.2}, and put \(h=e(H)\) and \(\lambda'=\lambda(H)\). Then $\lambda'\geq\lambda(S_{k,h})$, where $h$ is sufficiently large. {By Lemma~\ref{lemma2.1}, the lower bound on $\lambda(H)$ gives $\lambda(H)\ge\sqrt h$ for large $h$. Theorem~\ref{theorem2.3} gives the matching asymptotic upper bound, so} $\lambda'=(1+o(1))\sqrt h$.

Now by Theorem~\ref{theorem2.3}, there are disjoint sets $A,B\subseteq V(H)$ such that $d(H,K_{A,B})=o(h)$. Among all disjoint pairs $A,B\subseteq V(H)$, choose a pair minimizing $D:=d(H,K_{A,B})$, and, subject to this, minimizing the cardinality of $V_0:=V(H)\setminus(A\cup B)$. {After interchanging the parts if necessary, write $a=|A|\le b=|B|$. All degrees and edge counts of vertex sets below are taken in $H$. Since $|h-ab|\le D$, both parts are nonempty for large $h$, and}
\[
 D=o(h),\qquad ab=(1+o(1))h.
\]
An edge is called a \emph{missing cross edge} (resp. \emph{extra edge}) if it belongs to $E(K_{A,B})\setminus E(H)$ (resp. $E(H)\setminus E(K_{A,B})$). The minimality of $D$ and $|V_0|$ implies that
\begin{equation}
\begin{aligned}
 d_B(u)&\geq b/2 &&\text{for }u\in A,\\
 d_A(v)&\geq a/2 &&\text{for }v\in B,\\
 d_A(w)&<a/2,\ d_B(w)<b/2 &&\text{for }w\in V_0.
\end{aligned}\label{eq:part-degrees}
\end{equation}
Indeed, if $u\in A$ satisfies $d_B(u)<b/2$, then removing $u$ from $A$ replaces $b-d_B(u)$ missing cross edges with only $d_B(u)$ extra edges, which strictly decreases $D$. {The same argument applies to $B$. Moving $w\in V_0$ into $A$ changes $D$ by $b-2d_B(w)$. A negative change contradicts minimality of $D$, and a zero change contradicts minimality of $|V_0|$. Interchanging $A$ and $B$ gives the other strict inequality.}

Let $\mathbf{x}$ be a {nonnegative} unit Perron vector of $H$, and let $\mathbf{y}$ be a unit Perron vector of $K_{A,B}\cup |V_0|K_1$. Then $y_u$ is equal to $\frac{1}{\sqrt{2a}}$ (resp. $\frac{1}{\sqrt{2b}}$, $0$) if $u$ is in $A$ (resp. $B$, $V_0$).

\begin{lemma}\label{lemma3.3}
It holds that $\|\mathbf{x}-\mathbf{y}\|=o(1)$, and for $Y\subseteq V(H)$,
\[
 \sum_{v\in Y}x_v^2=\frac{|Y\cap A|}{2a}+\frac{|Y\cap B|}{2b}+o(1).
\]
In particular,
\[
 \max_{v\notin A}x_v\leq(2b)^{-1/2}+\|\mathbf{x}-\mathbf{y}\|=o(1).
\]
Moreover, $S_A:=\sum_{u\in A}x_u=(1+o(1))\sqrt{a/2}$ and $S_B:=\sum_{v\in B}x_v=(1+o(1))\sqrt{b/2}$.
\end{lemma}
\begin{proof}
Let $Q=A(K_{A,B}\cup |V_0|K_1)$. Each edge in the symmetric difference $(E(K_{A,B})\setminus E(H))\cup(E(H)\setminus E(K_{A,B}))$ contributes two entries of absolute value one to $A(H)-Q$. Then
\[
 \|A(H)\|-\|Q\|\leq\|A(H)-Q\|\leq\|A(H)-Q\|_F
 \leq\sqrt{2D}=o(\sqrt h)=o(\sqrt{ab}).
\]
Let $\mathbf{y}^*$ be a vector with $y_u^*=-y_u$ for $u\in B$, and $y_u^*=y_u$ for $u\in A\cup V_0$. Clearly, the two vectors $\mathbf{y},\mathbf{y}^*$ are orthonormal. Multiplication by $Q$ gives $Q\mathbf{y}=\sqrt{ab}\mathbf{y}$, $Q\mathbf{y}^*=-\sqrt{ab}\mathbf{y}^*$. {The range of $Q$ is spanned by the two part indicators, equivalently by $\mathbf y,\mathbf y^*$. Thus $Q$ vanishes on their orthogonal complement, and}
\[
 1-o(1)\leq\frac{\lambda'-\sqrt{2D}}{\sqrt{ab}}
 \leq\frac{\mathbf{x}^{{\mathsf T}}Q\mathbf{x}}{\sqrt{ab}}
 =(\mathbf{x}^{{\mathsf T}}\mathbf{y})^2-(\mathbf{x}^{{\mathsf T}}\mathbf{y}^*)^2
 \leq(\mathbf{x}^{{\mathsf T}}\mathbf{y})^2\leq 1.
\]
As $\mathbf{x}^{{\mathsf T}}\mathbf{y}\geq 0$, it tends to one. Thus $\|\mathbf{x}-\mathbf{y}\|^2=2(1-\mathbf{x}^{{\mathsf T}}\mathbf{y})=o(1)$, and so $\|\mathbf{x}-\mathbf{y}\|=o(1)$.

The Cauchy--Schwarz inequality gives
\[
 \sum_{v\in V(H)}|x_v^2-y_v^2|\leq\|\mathbf{x}-\mathbf{y}\|\|\mathbf{x}+\mathbf{y}\|=o(1).
\]
Then for each $Y\subseteq V(H)$,
\[
 \sum_{v\in Y}x_v^2=\sum_{v\in Y}y_v^2+o(1)=\frac{|Y\cap A|}{2a}+\frac{|Y\cap B|}{2b}+o(1).
\]
Since $b\ge\sqrt{ab}\to\infty$, every $v\notin A$ satisfies
$x_v\le y_v+\|\mathbf x-\mathbf y\|\le(2b)^{-1/2}+o(1)=o(1)$,
uniformly in $v$.

Finally, by the Cauchy--Schwarz inequality,
\[
 \left|S_A-\sqrt{a/2}\right|=\left|\sum_{u\in A}(x_u-y_u)\right|
 \leq\sqrt a\,\|\mathbf{x}-\mathbf{y}\|=o(1)\sqrt a,
\]
and
\[
 \left|S_B-\sqrt{b/2}\right|=\left|\sum_{u\in B}(x_u-y_u)\right|
 \leq\sqrt b\,\|\mathbf{x}-\mathbf{y}\|=o(1)\sqrt b,
\]
which give both sums.
\end{proof}

In Lemmas~\ref{lemma3.4}--\ref{lemma3.9}, \textquotedblleft$a$ is sufficiently large\textquotedblright\ refers to sequences for which $a\to\infty$ as $h\to\infty$. In Lemma~\ref{lemma3.9} we also assume $b/a\to\infty$.

\begin{lemma}\label{lemma3.4}
{For each fixed $0<{\delta}<1$, the following holds for sufficiently large $h$ along any sequence with $a\to\infty$.}
\[
 |U_{{\delta}}|\leq s-1,\quad\text{where }U_{{\delta}}=\{v\in V(H):d_A(v)\geq{\delta} a,\ d_B(v)\geq{\delta} b\}.
\]
\end{lemma}
\begin{proof}
Suppose that $|U_\delta|\ge s$, and reserve distinct vertices
$v_1,\ldots,v_s$ of $U_\delta$ as hubs. Call $u\in A$ good if
$b-d_B(u)\le\delta b/(2R)$. Since there are at most $D=o(ab)$
missing cross edges, at most $2RD/(\delta b)=o(a)$ vertices of $A$
are not good.

Construct the wheels in order. At step $i$, exclude all reserved hubs
and all vertices used in earlier wheels. The excluded set has size at
most $|V(F)|$. Since $d_A(v_i)\ge\delta a$, at least
$\delta a-o(a)-|V(F)|$ good neighbors of $v_i$ in $A$ remain.
Choose $r_i$ of them and denote their set by $L_i$. Each vertex of
$L_i$ misses at most $\delta b/(2R)$ vertices of $B$, so
\[
 \left|N_B(v_i)\cap\bigcap_{u\in L_i}N_B(u)\right|
 \ge \delta b-\frac{r_i\delta b}{2R}\ge\frac{\delta b}{2}.
\]
As $b\to\infty$, we can choose $r_i$ distinct vertices in this
intersection outside the excluded set. They are disjoint from $L_i$
because $A\cap B=\varnothing$. Lemma~\ref{lemma2.6} now gives a
wheel $W_{2r_i+1}$ with hub $v_i$ disjoint from all earlier wheels
and avoiding all later hubs. Completing the $s$ steps produces $F$
in $H$, a contradiction.
\end{proof}

\begin{lemma}\label{lemma3.5}
If $a$ is sufficiently large, then
\[
 d_B(u)\geq(1-2\eta)b\quad(u\in A\setminus U_\eta),\qquad
 d_A(v)\geq(1-2\eta)a\quad(v\in B\setminus U_\eta).
\]
Every vertex in $V_0\setminus U_\eta$ has degree at most $32k$, and all its incident edges are light. Consequently, $|V_0\setminus U_\eta|\leq 2(k-1)$.
\end{lemma}
\begin{proof}
Note that $\Delta(K_{A,B})=b$, and the $D$ edge edits from $K_{A,B}$ to $H$ can increase the degree of any one vertex by at most $D$. Hence $\Delta(H)\leq b+D=h/a+o(h)=o(h)$. { Thus $d_H(v)\le\varepsilon h/8$ for every $v$ when $h$ is sufficiently large. Since $\lambda'\ge\sqrt h$, Lemma~\ref{lemma2.4} applies with $t=k$.} Note that $H$ has no isolated vertices. For $v\in V(H)$, the eigenvector equation, the Cauchy--Schwarz inequality and {the degree estimate in Lemma~\ref{lemma2.4}} give
\[
 \sum_{w\in N(v)}x_w^2\geq\frac{(\sum_{w\in N(v)}x_w)^2}{d(v)}
 =\frac{(\lambda')^2x_v^2}{d(v)}\geq\frac{hx_v^2}{d(v)}
 \geq\frac{1-20\varepsilon}{2}-\frac{4k}{d(v)}.
\]
Taking $Y=N(v)$ in {Lemma~\ref{lemma3.3}} gives
\[
 \frac{d_A(v)}a+\frac{d_B(v)}b\geq1-20\varepsilon-\frac{8k}{d(v)}-o(1).
\]
If $v\in A\setminus U_\eta$, then by \eqref{eq:part-degrees}, $\frac{d_B(v)}b\geq1/2$. It follows that $\frac{d_A(v)}a<\eta$ and $d(v)\geq b/2$. Consequently $\frac{d_B(v)}b\geq1-20\varepsilon-\eta-16k/b-o(1)\geq1-2\eta$.

If $v\in B\setminus U_\eta$, then by \eqref{eq:part-degrees}, $\frac{d_A(v)}a\geq1/2$. It follows that $\frac{d_B(v)}b<\eta$ and $d(v)\geq a/2$. Consequently $\frac{d_A(v)}a\geq1-20\varepsilon-\eta-16k/a-o(1)\geq1-2\eta$.

Now take $v\in V_0\setminus U_\eta$. By \eqref{eq:part-degrees}, both $\frac{d_A(v)}a$ and $\frac{d_B(v)}b$ are less than $1/2$, and at least one is less than $\eta$. Substituting their sum into {the preceding degree bound} yields
\[
 8k\geq (1/2-\eta-20\varepsilon-o(1))d(v)\geq\frac{d(v)}4,
\]
and so $d(v)\leq32k$.

By Lemma~\ref{lemma3.3}, $x_{\max}\leq(2a)^{-1/2}+\|\mathbf{x}-\mathbf{y}\|=o(1)$, where $x_{\max}=\max\{x_u:u\in V(H)\}$. If $vw$ is an edge at $v\in V_0\setminus U_\eta$, then $\lambda' x_v\leq d(v)x_{\max}$, so
\[
 \sqrt h\,x_vx_w\leq\sqrt h\,\frac{d(v)x_{\max}}{\lambda'}x_{\max}
 \leq(\sqrt h/\lambda')32k x_{\max}^2=o(1).
\]
This is less than $(1-4\varepsilon)/4$, and so $vw$ is light. Lemma~\ref{lemma2.4} allows at most $k-1$ such edges in $H$, giving the stated bound on the number of their endpoints.
\end{proof}

\begin{lemma}\label{lemma3.6}
If $a$ is sufficiently large, then there is a set $Z\supseteq V_0\cup U_\eta$ with
\[
 |Z|\leq2(k-1)+(s-1)(R+2)
\]
such that both $\Delta(A\setminus Z)$ and $\Delta(B\setminus Z)$ are at most $R-1$.
\end{lemma}
\begin{proof}
Take a maximal family $\mathcal K$ of vertex-disjoint copies of $K_{1,R}$, each contained in $H[A\setminus U_\eta]$ or $H[B\setminus U_\eta]$. If $\mathcal K$ contains $s$ stars, then for $1\leq i\leq s$, keep $r_i$ leaves of the $i$-th one.

For the $i$-th star, if it lies in $H[A\setminus U_\eta]$, then by {Lemma~\ref{lemma3.5}}, each of its $r_i+1$ vertices misses at most $2\eta b$ vertices of $B$. Thus at least $[1-2\eta(r_i+1)]b$ vertices of $B$ are adjacent to all of it. Similarly, for the $i$-th star, if it lies in $H[B\setminus U_\eta]$, then all of its $r_i+1$ vertices have at least $[1-2\eta(r_i+1)]a$ common neighbors in $A$. Both bounds $[1-2\eta(r_i+1)]b$ and $[1-2\eta(r_i+1)]a$ exceed $|V(F)|$. When extending the $i$-th star, exclude the vertices of all $s$ retained stars and the common neighbors used in earlier extensions. This excludes at most $\sum_{j=1}^s(r_j+1)+\sum_{j<i}r_j\leq |V(F)|-r_i$ vertices, so at least $r_i$ fresh common neighbors remain. Using Lemma~\ref{lemma2.6} successively would then give $F\subseteq H$, a contradiction. Therefore, $\mathcal K$ has at most $s-1$ stars.

Take $Z$ to be the union of the vertices of the stars in $\mathcal K$ and $V_0\cup U_\eta$. Lemmas~\ref{lemma3.4} and~\ref{lemma3.5} give
\[
 |Z|\leq(s-1)(R+1)+|U_\eta|+|V_0\setminus U_\eta|\leq(s-1)(R+2)+2(k-1).
\]
By the maximality of $\mathcal K$, it follows that $\Delta(A\setminus Z)\leq R-1$ and $\Delta(B\setminus Z)\leq R-1$.
\end{proof}

\begin{lemma}\label{lemma3.7}
If $a$ is sufficiently large, then $x_{\max}=O_k(a^{-1/2})$, and for some $\theta_h\ge 0$ with $\theta_h=o(1)$,
\begin{equation}
x_u\le\frac{1+\theta_h}{\sqrt{2a}}\quad(u\in A\setminus Z),\qquad
x_v\le\frac{1+\theta_h}{\sqrt{2b}}\quad(v\in B\setminus Z).\label{eq:regular-coordinates}
\end{equation}
For $w\in Z$,
\begin{equation}
\sqrt{2}\lambda'x_w\le (1+\theta_h)\left(\frac{d_{A\setminus Z}(w)}{\sqrt{a}}+
\frac{d_{B\setminus Z}(w)}{\sqrt{b}}\right)+O_k(a^{-1/2}),\label{eq:exceptional-coordinates}
\end{equation}
where $Z$ is constructed as in Lemma~\ref{lemma3.6}.
\end{lemma}
\begin{proof}
Applying the eigenvector equation at a vertex $u^*\in V(H)$ with coordinate $x_{\max}$ gives
\[
\begin{aligned}
\lambda' x_{\max}&=\sum_{u\in N_{A\setminus Z}(u^*)}x_u+
\sum_{v\in N_{B\setminus Z}(u^*)}x_v+\sum_{w\in N_Z(u^*)}x_w\\
&\le S_A+S_B+|Z|x_{\max}.
\end{aligned}
\]
Combining this with Lemmas~\ref{lemma3.3} and \ref{lemma3.6}, one has
\[
(\lambda'-2(k-1)-(s-1)(R+2))x_{\max}\le S_A+S_B=O(\sqrt b).
\]
As $\lambda'=(1+o(1))\sqrt{ab}$, this gives $x_{\max}=O_k(a^{-1/2})$.

For $u\in A\setminus Z$, applying the eigenvector equation at $u$ gives
\[
\lambda'x_u=\sum_{w\in N_{A\setminus Z}(u)}x_w+\sum_{v\in N_{B\setminus Z}(u)}x_v+\sum_{v'\in N_Z(u)}x_{v'}.
\]
Combining this with Lemma~\ref{lemma3.6}, one has
\[
\begin{aligned}
\lambda' x_u&\le S_B+\Delta(A\setminus Z)x_{\max}+|Z|x_{\max}\\
&\le S_B+(2(k-1)+s(R+2)-3)x_{\max}.
\end{aligned}
\]
For $v\in B\setminus Z$, applying the eigenvector equation at $v$ gives
\[
\lambda' x_v=\sum_{w\in N_{A\setminus Z}(v)}x_w+\sum_{u\in N_{B\setminus Z}(v)}x_u+\sum_{v'\in N_Z(v)}x_{v'}.
\]
Combining this with Lemma~\ref{lemma3.6}, one has
\[
\begin{aligned}
\lambda' x_v&\le S_A+\Delta(B\setminus Z)x_{\max}+|Z|x_{\max}\\
&\le S_A+(2(k-1)+s(R+2)-3)x_{\max}.
\end{aligned}
\]
{Multiply the bounds on $\lambda'x_u$ and $\lambda'x_v$ by $\sqrt{2a}/\lambda'$ and $\sqrt{2b}/\lambda'$, respectively.} The estimates for $S_A,S_B$ in Lemma~\ref{lemma3.3} then give
\[
\sqrt{2a}x_u\le (1+o(1))\frac{\sqrt{ab}}{\lambda'}+O_k(1/\lambda'),\qquad
\sqrt{2b}x_v\le (1+o(1))\frac{\sqrt{ab}}{\lambda'}+O_k(1/a).
\]
Both right-hand sides tend to one, uniformly over the indicated vertices. This gives a common $\theta_h$ in \eqref{eq:regular-coordinates}.

Finally, for $w\in Z$, applying the eigenvector equation at $w$ gives
\[
\begin{aligned}
\lambda'x_w&=\sum_{w'\in N_{A\setminus Z}(w)}x_{w'}+\sum_{u\in N_{B\setminus Z}(w)}x_u+\sum_{v\in N_Z(w)}x_v\\
&\le d_{A\setminus Z}(w)\frac{1+\theta_h}{\sqrt{2a}}+d_{B\setminus Z}(w)\frac{1+\theta_h}{\sqrt{2b}}+|Z|x_{\max}.
\end{aligned}
\]
Multiplying this inequality by $\sqrt{2}$ gives \eqref{eq:exceptional-coordinates}.
\end{proof}

\begin{lemma}\label{lemma3.8}
Along any sequence with $a\to\infty$ and $b/a$ bounded, we have
$\frac{(\lambda')^2-h}{\lambda'}\le 2(s-1)+R-1+o(1)$.
\end{lemma}
\begin{proof}
Let $Z$ be a set constructed as in Lemma~\ref{lemma3.6}, and consider $A,B,Z$ as subsets of $V(H)$. By Lemma~\ref{lemma3.6},
\[
e(A\setminus Z)\le (R-1)a/2,\qquad e(B\setminus Z)\le (R-1)b/2,
\]
and so by Lemma~\ref{lemma3.7},
\begin{align*}
2\sum_{uv\in E(A\setminus Z)}x_ux_v&\le \frac{(1+\theta_h)^2 e(A\setminus Z)}a,\quad
2\sum_{uv\in E(B\setminus Z)}x_ux_v\le \frac{(1+\theta_h)^2 e(B\setminus Z)}b,
\end{align*}
where $\theta_h\ge 0$ with $\theta_h=o(1)$. On the other hand, the Cauchy--Schwarz inequality gives
\[
\begin{aligned}
2\sum_{uv\in E(A\setminus Z,B\setminus Z)}x_ux_v
&\le 2\sqrt{e(A\setminus Z,B\setminus Z)}
\left(\sum_{uv\in E(A\setminus Z,B\setminus Z)}x_u^2x_v^2\right)^{1/2}\\
&\le 2\sqrt{e(A\setminus Z,B\setminus Z)}\|\mathbf{x}_{A\setminus Z}\|\|\mathbf{x}_{B\setminus Z}\|\\
&\le \sqrt{e(A\setminus Z,B\setminus Z)}(\|\mathbf{x}_{A\setminus Z}\|^2+\|\mathbf{x}_{B\setminus Z}\|^2)\\
&=\sqrt{e(A\setminus Z,B\setminus Z)}(1-\|\mathbf{x}_Z\|^2).
\end{aligned}
\]
For the edges with at least one endpoint in $Z$, summing the eigenvector equations $\lambda'x_w^2=x_w\sum_{v\in N(w)}x_v$ over $w\in Z$ gives
\[
\lambda'\sum_{w\in Z}x_w^2=\sum_{w\in Z}\sum_{v\in N(w)}x_wx_v
=\sum_{w\in Z}\sum_{v\in N_{V(H)\setminus Z}(w)}x_wx_v+2\sum_{wv\in E(Z)}x_wx_v,
\]
and so
\[
2\sum_{uv\in E(Z,V(H)\setminus Z)}x_ux_v+2\sum_{uv\in E(Z)}x_ux_v
\le 2\lambda'\sum_{w\in Z}x_w^2=2\lambda'\|\mathbf{x}_Z\|^2.
\]
{Adding the bounds for the edges inside each part outside $Z$, the cross edges outside $Z$, and the edges meeting $Z$ gives}
\[
\begin{aligned}
\lambda'&=\mathbf{x}^{{\mathsf T}}A(H)\mathbf{x}=2\sum_{uv\in E(H)}x_ux_v\\
&=2\sum_{uv\in E(A\setminus Z)}x_ux_v+2\sum_{uv\in E(B\setminus Z)}x_ux_v+2\sum_{uv\in E(A\setminus Z,B\setminus Z)}x_ux_v\\
&\quad {+}\,2\sum_{uv\in E(Z,V(H)\setminus Z)}x_ux_v+2\sum_{uv\in E(Z)}x_ux_v\\
&\le \frac{(1+\theta_h)^2e(A\setminus Z)}{a}+\frac{(1+\theta_h)^2e(B\setminus Z)}{b}\\
&\quad +\sqrt{e(A\setminus Z,B\setminus Z)}(1-\|\mathbf{x}_Z\|^2)+2\lambda'\|\mathbf{x}_Z\|^2,
\end{aligned}
\]
and so
\[
\begin{aligned}
\lambda'-\sqrt{e(A\setminus Z,B\setminus Z)}&\le
\frac{(1+\theta_h)^2e(A\setminus Z)}a+\frac{(1+\theta_h)^2e(B\setminus Z)}b\\
&\quad+\left(2\lambda'-\sqrt{e(A\setminus Z,B\setminus Z)}\right)\|\mathbf{x}_Z\|^2.
\end{aligned}
\]
Note that there are at most $D$ missing cross edges, and discarding the vertices of $Z$ loses at most $|Z|(a+b)$ more edges. Hence $0\le ab-e(A\setminus Z,B\setminus Z)\le D+|Z|(a+b)=o(ab)$, and so $\sqrt{e(A\setminus Z,B\setminus Z)}=(1-o(1))\sqrt{ab}=(1-o(1))\lambda'$. Note also that $b/a$ is bounded. By Lemmas~\ref{lemma3.6} and \ref{lemma3.7}, one sees $\|\mathbf{x}_Z\|^2=O(1/\lambda')$.

Multiplying {the preceding bound} by $\lambda'+\sqrt{e(A\setminus Z,B\setminus Z)}$ yields
\[
\begin{aligned}
(\lambda')^2-e(A\setminus Z,B\setminus Z)&\le
\frac{2(1+\theta_h)^2e(A\setminus Z)\lambda'}a+\frac{2(1+\theta_h)^2e(B\setminus Z)\lambda'}b\\
&\quad+2(\lambda')^2\|\mathbf{x}_Z\|^2+o(\lambda').
\end{aligned}
\]
{Fix $M$ such that $b/a\le M$ along the sequence. The leading term on the right of \eqref{eq:exceptional-coordinates} is $O(\sqrt a+\sqrt b)$, so its product with the $O_k(a^{-1/2})$ error is $O_{k,M}(1)$.} For $w\in Z$, squaring \eqref{eq:exceptional-coordinates} gives
\[
\begin{aligned}
2(\lambda')^2x_w^2&\le (1+\theta_h)^2\left(\frac{{d_{A\setminus Z}(w)^2}}a+\frac{{d_{B\setminus Z}(w)^2}}b
+\frac{2d_{A\setminus Z}(w)d_{B\setminus Z}(w)}{\sqrt{ab}}\right)+{{O_{k,M}(1)}}\\
&=\frac{{d_{A\setminus Z}(w)^2}}a+\frac{{d_{B\setminus Z}(w)^2}}b+
\frac{2d_{A\setminus Z}(w)d_{B\setminus Z}(w)}{\sqrt{ab}}+o(\lambda').
\end{aligned}
\]
Also
\[
\begin{aligned}
&\frac{{d_{A\setminus Z}(w)^2}}a+\frac{{d_{B\setminus Z}(w)^2}}b+\frac{2d_{A\setminus Z}(w)d_{B\setminus Z}(w)}{\sqrt{ab}}-d_{A\setminus Z}(w)-d_{B\setminus Z}(w)\\
&=-d_{A\setminus Z}(w)\left(1-\frac{d_{A\setminus Z}(w)}a\right)-d_{B\setminus Z}(w)\left(1-\frac{d_{B\setminus Z}(w)}b\right)
+\frac{2d_{A\setminus Z}(w)d_{B\setminus Z}(w)}{\sqrt{ab}}\\
&\le \frac{2d_{A\setminus Z}(w)d_{B\setminus Z}(w)}{\sqrt{ab}}.
\end{aligned}
\]
{Recall that} $\lambda'=(1+o(1))\sqrt{ab}$, $\theta_h=o(1)$ and
\[
h=e(A\setminus Z,B\setminus Z)+e(A\setminus Z)+e(B\setminus Z)+e(Z)+
\sum_{w\in Z}(d_{A\setminus Z}(w)+d_{B\setminus Z}(w)).
\]
{Subtracting this edge count from the upper bound on $(\lambda')^2$ and applying the estimates for the vertices of $Z$ gives}
\begin{equation}
\begin{aligned}
(\lambda')^2-h&\le \left(2\sqrt{b/a}-1\right)e(A\setminus Z)+\left(2\sqrt{a/b}-1\right)e(B\setminus Z)\\
&\quad+\frac{2}{\sqrt{ab}}\sum_{w\in Z}d_{A\setminus Z}(w)d_{B\setminus Z}(w)+o(\lambda').
\end{aligned}\label{eq:balanced-excess}
\end{equation}
When $\sqrt{a/b}\ge 1/2$, both $2\sqrt{b/a}-1$ and $2\sqrt{a/b}-1$ are nonnegative, and so by Lemma~\ref{lemma3.6},
\[
\begin{aligned}
&\left(2\sqrt{b/a}-1\right)e(A\setminus Z)+\left(2\sqrt{a/b}-1\right)e(B\setminus Z)\\
&\le \frac{R-1}{2}\left[\left(2\sqrt{b/a}-1\right)a+\left(2\sqrt{a/b}-1\right)b\right]\\
&=(R-1)\sqrt{ab}\left(2-\frac{\sqrt{a/b}+\sqrt{b/a}}2\right)\\
&\le(R-1)\sqrt{ab}.
\end{aligned}
\]
When $\sqrt{a/b}<1/2$, $2\sqrt{a/b}-1$ is negative, $2\sqrt{b/a}-1$ is nonnegative, and by Lemma~\ref{lemma3.6},
\[
\left(2\sqrt{b/a}-1\right)e(A\setminus Z)\le\frac{R-1}2\left(2\sqrt{ab}-a\right)\le(R-1)\sqrt{ab}.
\]
Finally, fix $0<{\delta}<1$. For $w\in Z$, if $w\notin U_{{\delta}}$, then at least one of the two fractions $d_{A\setminus Z}(w)/a,d_{B\setminus Z}(w)/b$ is less than ${\delta}$, and each fraction is at most one. On the other hand, by Lemma~\ref{lemma3.4}, at most $s-1$ vertices are in $U_{{\delta}}$. Thus
\[
\sum_{w\in Z}\frac{d_{A\setminus Z}(w)d_{B\setminus Z}(w)}{ab}\le s-1+{\delta} |Z|.
\]
{Substituting the two sign cases and this bound for the sum over $Z$ into \eqref{eq:balanced-excess} gives}
\[
\begin{aligned}
\frac{(\lambda')^2-h}{\lambda'}&\le\frac{(R-1)\sqrt{ab}}{\lambda'}+
\frac{2\sqrt{ab}(s-1+{\delta}|Z|)}{\lambda'}+o(1)\\
&= R-1+2(s-1+{\delta}|Z|)+o(1).
\end{aligned}
\]
Lemma~\ref{lemma3.6} bounds $|Z|$ independently of $h$ and ${\delta}$. Taking the limit superior as $h\to\infty$ for each fixed ${\delta}$ and then letting ${\delta}$ decrease to zero shows
$\frac{(\lambda')^2-h}{\lambda'}\le R-1+2(s-1)+o(1)$.
\end{proof}

\begin{lemma}\label{lemma3.9}
Along any sequence with $a\to\infty$ and $b/a\to\infty$, we have $|A\cup(B\cap U_\eta)|=a+O_k(1)$, $|(B\setminus U_\eta)\cup V_0|=b+O_k(1)$, $e((B\setminus U_\eta)\cup V_0)\le k-1$, and
\[
d_{(B\setminus U_\eta)\cup V_0}(v)\ge(1-4\eta)|(B\setminus U_\eta)\cup V_0|
\quad\text{for $v\in A\cup(B\cap U_\eta)$}.
\]
\end{lemma}
\begin{proof}
Let $Z$ be a set constructed as in Lemma~\ref{lemma3.6}, and consider $A,B,Z$ as subsets of $V(H)$. For $w\in Z$, since $a$ is sufficiently large and $ab=(1+o(1))h$, one has
\[
d_A(w)+d_B(w)\le d_H(w)=d_{A\setminus Z}(w)+d_{B\setminus Z}(w)+d_Z(w)\le a+b+|Z|=o(h).
\]
Together with {the degree estimate in Lemma~\ref{lemma2.4}}, \eqref{eq:exceptional-coordinates} and $(\lambda')^2\ge h$, one gets
\[
\begin{aligned}
(1-20\varepsilon)(d_A(w)+d_B(w))&\le 2hx_w^2+8k\\
&\le\left[(1+\theta_h)\left(\frac{d_{A\setminus Z}(w)}{\sqrt a}+\frac{d_{B\setminus Z}(w)}{\sqrt b}\right)+O_k(a^{-1/2})\right]^2+8k .
\end{aligned}
\]
Since $b/a\to\infty$, we have $d_{A\setminus Z}(w)/\sqrt{ab}\le\sqrt{a/b}=o(1)$. Also $d_{B\setminus Z}(w)/b\le d_B(w)/b\le 1$ and $\theta_h=o(1)$. Thus, if $d_B(w)\ge\eta b$, {dividing the squared coordinate bound above} by $b$ gives
\[
(1-20\varepsilon)\frac{d_B(w)}b\le\frac{{d_B(w)^2}}{b^2}+o(1).
\]
Since \(\eta>0\) is fixed and $\frac{d_B(w)}b\ge\eta$, {dividing the last inequality} by $\frac{d_B(w)}b$ gives
\[
\frac{d_B(w)}b\ge 1-20\varepsilon-o(1).
\]
If $d_B(w)<\eta b$, then by {the squared coordinate bound}, one gets
\[
\begin{aligned}
(1-20\varepsilon)(d_A(w)+d_B(w))
&\le\left[(1+\theta_h)\left(\frac{d_{A\setminus Z}(w)}{\sqrt a}+\frac{d_{B\setminus Z}(w)}{\sqrt b}\right)+O_k(a^{-1/2})\right]^2+8k\\
&\le 2\left[\frac{(1+\theta_h)d_{A\setminus Z}(w)}{\sqrt a}+O_k(a^{-1/2})\right]^2+\frac{2(1+\theta_h)^2{d_{B\setminus Z}(w)^2}}b+8k\\
&\le O_k(a)+2(1+\theta_h)^2\eta d_B(w)+8k,
\end{aligned}
\]
and so
\[
[1-20\varepsilon-2(1+\theta_h)^2\eta]d_B(w)\le O_k(a)+8k.
\]
Since $\theta_h=o(1)$, $\eta=1/[200(k+1)]$ and $\varepsilon=\eta/200$, {the last inequality} gives $\frac{d_B(w)}{2}\le O_k(a)+8k$, and so $d_B(w)=O_k(a)$. Substituting it back into \eqref{eq:exceptional-coordinates} gives $\lambda'x_w=O_k(\sqrt a+a/\sqrt b+1/\sqrt a)=O_k(\sqrt a)$, and hence $x_w=O_k(b^{-1/2})$.

Now for every $w\in Z$, if $w\in U_\eta$, then $d_B(w)\ge\eta b$, and therefore, {the estimate for $d_B(w)\ge\eta b$} gives $d_B(w)\ge(1-20\varepsilon-o(1))b>b/2$. By \eqref{eq:part-degrees}, $w\notin V_0$. Since $U_\eta\subseteq Z$, it follows that $V_0\cap U_\eta=\varnothing$, and every edge incident with $V_0$ is light by Lemma~\ref{lemma3.5}. If $w\in Z\cap(B\setminus U_\eta)$, then by \eqref{eq:part-degrees}, $d_A(w)\ge a/2$, and so by the definition of $U_\eta$, $d_B(w)<\eta b$. Therefore $x_w=O_k(b^{-1/2})$. For $w\in B\setminus Z$, the same bound follows directly from \eqref{eq:regular-coordinates}. Now every edge $uv$ within $B\setminus U_\eta$ satisfies $\sqrt h x_ux_v=O_k(\sqrt h/b)=O_k(\sqrt{a/b})=o(1)$, and hence is a light edge. Together with Lemma~\ref{lemma3.5}, this shows that all edges of $H[(B\setminus U_\eta)\cup V_0]$ are light. Now Lemma~\ref{lemma2.4} gives $e(H[(B\setminus U_\eta)\cup V_0])\le k-1$.

For $v\in A\setminus U_\eta$, by {Lemma~\ref{lemma3.5}}, $d_B(v)\ge(1-2\eta)b$. For $v\in(A\cap U_\eta)\cup(B\cap U_\eta)$, one has $d_B(v)\ge\eta b$, and so by {the same large-degree estimate}, $d_B(v)\ge(1-20\varepsilon-o(1))b\ge(1-2\eta)b$. Thus $d_B(v)\ge(1-2\eta)b$ for every $v\in A\cup(B\cap U_\eta)$. On the other hand, by {Lemma~\ref{lemma3.4}} and Lemma~\ref{lemma3.5}, $|B\cap U_\eta|\le|U_\eta|\le s-1$ and $|V_0|=|V_0\setminus U_\eta|\le 2(k-1)$. Hence $|A\cup (B\cap U_\eta)|=|A|+|B\cap U_\eta|=a+O_k(1)$, and $|(B\setminus U_\eta)\cup V_0|=|B\setminus U_\eta|+|V_0|=b+O_k(1)$. In passing from $B$ to $(B\setminus U_\eta)\cup V_0$ a vertex loses at most $|B\cap U_\eta|$ neighbors, so for $v\in A\cup(B\cap U_\eta)$,
\[
d_{(B\setminus U_\eta)\cup V_0}(v)\ge(1-2\eta)b-|B\cap U_\eta|\ge(1-4\eta)|(B\setminus U_\eta)\cup V_0|.
\]
This completes the proof of this lemma.
\end{proof}

\begin{lemma}\label{lemma3.10}
Write $h=\binom{k}{2}+qk+r$, where $0\le r<k$. Then
\begin{equation}
 (\lambda')^2-(k-1)\lambda'-h+\binom{k}{2}\ge -\frac{r(k-r)}{k}. \label{eq:residue-lower}
\end{equation}
In particular,
\begin{equation}
 \frac{(\lambda')^2-h}{\lambda'}\ge k-1-O_k(1/\lambda'). \label{eq:excess-lower}
\end{equation}
\end{lemma}
\begin{proof}
{Let $K$ denote the distinguished $k$-clique of $S_{k,h}$. Set $z_v=1$ for $v\in K$ and $z_w=d_{S_{k,h}}(w)/\lambda'$ for $w\in V(S_{k,h})\setminus K$.} Then $\|\mathbf z\|^2=k+(qk^2+r^2)/(\lambda')^2$. By Lemma~\ref{lemma3.2} and the Rayleigh quotient, one gets
\[
 \lambda'\ge\lambda(S_{k,h})\ge
 \frac{\mathbf z^{{\mathsf T}} A(S_{k,h})\mathbf z}{\|\mathbf z\|^2}
 \mathrel{{=}}\frac{k(k-1)+\frac{2(qk^2+r^2)}{\lambda'}}
 {k+(qk^2+r^2)/(\lambda')^2},
\]
and so
\[
 (\lambda')^2-(k-1)\lambda'\ge qk+\frac{r^2}{k}.
\]
{Since $qk+r=h-\binom{k}{2}$, this is \eqref{eq:residue-lower}. Dividing by $\lambda'$ and using $r(k-r)\le k^2/4$ gives \eqref{eq:excess-lower}.}
\end{proof}

\begin{lemma}\label{lemma3.11}
For $C\subseteq V(H)$, put $\bar C=V(H)\setminus C$. If $\sum_{v\in C}x_v>0$, then
\begin{align}
 (\lambda')^2-h&+\left(1-\frac{2|C|\max_{w\in\bar C}x_w}{\sum_{v\in C}x_v}\right)e(\bar C)
 +\frac{\min_{v\in C}x_v}{\sum_{v\in C}x_v}
 \sum_{w\in\bar C}d_C(w)\bigl(|C|-d_C(w)\bigr) \notag\\
 &\le \frac{\lambda'}{\sum_{v\in C}x_v}\sum_{v\in C}d_C(v)x_v-e(C), \label{eq:subset-bound}
\end{align}
where we interpret $\max_{w\in\bar C}x_w$ as zero if $\bar C=\varnothing$.
\end{lemma}
\begin{proof}
By the eigenvector equation $A(H)\mathbf x=\lambda'\mathbf x$, one gets
\begin{align*}
 \lambda'\sum_{v\in C}x_v
 &=\sum_{v\in C}\lambda'x_v
 =\sum_{v\in C}\sum_{u\in N_H(v)}x_u
 =\sum_{v\in C}\sum_{u\in N_C(v)}x_u+
  \sum_{v\in C}\sum_{w\in N_{\bar C}(v)}x_w \\
 &=\sum_{u\in C}d_C(u)x_u+\sum_{w\in\bar C}d_C(w)x_w.
\end{align*}
The eigenvector equation $A(H)\mathbf x=\lambda'\mathbf x$ again gives
\[
 \lambda'\sum_{w\in\bar C}d_C(w)x_w
 =\sum_{w\in\bar C}d_C(w)\sum_{u\in N_C(w)}x_u
 +\sum_{w\in\bar C}d_C(w)\sum_{v\in N_{\bar C}(w)}x_v,
\]
where
\begin{align*}
 \sum_{w\in\bar C}d_C(w)\sum_{u\in N_C(w)}x_u
 &=\sum_{w\in\bar C}d_C(w)\sum_{u\in C}x_u
 -\sum_{w\in\bar C}d_C(w)\sum_{u\in C\setminus N_C(w)}x_u \\
 &\le \sum_{w\in\bar C}d_C(w)\sum_{u\in C}x_u
 -\min_{u\in C}x_u\sum_{w\in\bar C}d_C(w)\bigl(|C|-d_C(w)\bigr),
\end{align*}
and
\[
 \sum_{w\in\bar C}d_C(w)\sum_{v\in N_{\bar C}(w)}x_v
 \le |C|\sum_{w\in\bar C}\sum_{v\in N_{\bar C}(w)}x_v
 \le |C|\max_{v\in\bar C}x_v\sum_{w\in\bar C}d_{\bar C}(w)
 =2e(\bar C)|C|\max_{v\in\bar C}x_v.
\]
{Multiply the first identity in the proof by $\lambda'$, substitute the two bounds for the contributions from $\bar C$, and divide by $\sum_{v\in C}x_v>0$. Using $h=e(C)+\sum_{w\in\bar C}d_C(w)+e(\bar C)$ then gives \eqref{eq:subset-bound}.}
\end{proof}

\begin{lemma}\label{lemma3.12}
There exists a constant $c=c(k)$ such that $a\le c$.
\end{lemma}
\begin{proof}
{If $a$ were unbounded, there would be a sequence of cores with $h\to\infty$ and $a\to\infty$. Passing to a subsequence, assume $a/b\to\alpha\in[0,1]$. By \eqref{eq:excess-lower},
\[
 \liminf_{h\to\infty}\frac{(\lambda')^2-h}{\lambda'}\ge k-1 .
\]
If $\alpha>0$, the ratio $b/a$ is bounded along this subsequence. Lemma~\ref{lemma3.8} bounds the corresponding limit superior by $2(s-1)+R-1$. For $r_t=R$, however,
\[
 (k-1)-[2(s-1)+R-1]=\sum_{i\ne t}(r_i-1)\ge s-1>0 .
\]
This rules out $\alpha>0$. If $\alpha=0$, then $a\to\infty$ and $b/a\to\infty$. By Lemma~\ref{lemma3.9}, the sets}
\[
 C=A\cup(B\cap U_\eta),\qquad \bar C=(B\setminus U_\eta)\cup V_0
\]
satisfy $|C|=a+O_k(1)$, $|\bar C|=b+O_k(1)$, and $e(\bar C)\le k-1$, $d_{\bar C}(v)\ge(1-4\eta)|\bar C|$ $(v\in C)$.

If $H[C]$ contained $T$, then the $k+1$ vertices of that copy would therefore have at least $[1-4\eta(k+1)]|\bar C|$ common neighbors in $\bar C$. Choose pairwise disjoint sets \(Y_1,\ldots,Y_s\) of these common neighbors such that \(|Y_i|=r_i\) for every \(i\). By Lemma~\ref{lemma2.6}, the \(i\)-th star together with \(Y_i\) contains a copy of \(W_{2r_i+1}\). Lemma~\ref{lemma2.6} then extends each star of $T$ to its prescribed wheel. These wheels are vertex-disjoint, contradicting $F$-freeness of $H$. Thus $H[C]$ is $T$-free.

To apply \eqref{eq:subset-bound}, we next bound the largest coordinate of $\mathbf x_C$. For $v\in C\setminus Z$, we have $v\in A\setminus Z$, where \eqref{eq:regular-coordinates} gives $\sqrt{2a}\,x_v\le1+o(1)$. For $v\in C\cap Z$, using $d_{A\setminus Z}(v)\le a$ and $d_{B\setminus Z}(v)\le b$ in \eqref{eq:exceptional-coordinates} gives
\[
 \sqrt{2a}x_v\le(1+\theta_h)\frac{a+\sqrt{ab}}{\lambda'}+O_k(1/\lambda')=1+o(1),
\]
since $\lambda'=(1+o(1))\sqrt{ab}$ and $a/b$ tends to $0$. Hence $\sqrt{2a}\max_{u\in C}x_u\le1+o(1)$.

Now by Lemma~\ref{lemma3.3} and $|C|=a+O_k(1)$, one gets
\[
 \frac{\sum_{v\in C}x_v}{|C|}\ge\frac{\sum_{v\in A}x_v}{|C|}=\frac{1+o(1)}{\sqrt{2a}}.
\]
It follows that
\[
 \frac{\max_{u\in C}x_u}{\sum_{v\in C}x_v}\le\frac{1+o(1)}{|C|},\qquad
 \frac{|C|\max_{w\in\bar C}x_w}{\sum_{v\in C}x_v}=O_k(1),
\]
where the second estimate uses $x_{\max}=O_k(a^{-1/2})$ from Lemma~\ref{lemma3.7}.

{In \eqref{eq:subset-bound} the coefficient of $e(\bar C)$ is bounded in absolute value by the second estimate above. Since $e(\bar C)\le k-1$, moving this term to the right and dividing by $\lambda'$ costs at most $O_k(1/\lambda')$, regardless of its sign. The degree-defect sum on the left is nonnegative, as is $e(C)$. Dropping these terms in the resulting upper bound gives}
\[
 \frac{(\lambda')^2-h}{\lambda'}\le
 \frac{\max_{u\in C}x_u}{\sum_{v\in C}x_v}\sum_{u\in C}d_C(u)+O_k(1/\lambda')
 \le(1+o(1))\frac{2e(C)}{|C|}+o(1).
\]
Now $H[C]$ is $T$-free and $|C|=a+O_k(1)\to\infty$.
Applying the order-dependent bound of Lemma~\ref{lemma2.8} gives
\[
 \frac{2e(C)}{|C|}\le k-2+\frac{k}{|C|}=k-2+o(1).
\]
Thus $\bigl((\lambda')^2-h\bigr)/\lambda'\le k-2+o(1)$, whereas
\eqref{eq:excess-lower} gives a lower bound of $k-1-o(1)$.
This rules out $\alpha=0$ as well.

Hence there exists a constant $c=c(k)$ such that $a\le c$. {For a fixed $k$, there are only finitely many admissible tuples $(s,r_1,\ldots,r_s)$, so the bound may be chosen uniformly over them.}
\end{proof}

\begin{lemma}\label{lemma3.13}
We have $a=k$ and $H[A]\cong K_k$.
\end{lemma}
\begin{proof}
By Lemma~\ref{lemma3.12}, $a$ is bounded. Thus $ab=(1+o(1))h$ gives $b=\Theta_k(h)$. {Each vertex of $B$ missing at least one neighbor in $A$ contributes} at least one missing cross edge. There are at most $D=o(h)=o(b)$ such edges, so $b-o(b)$ vertices of $B$ are adjacent to all vertices of $A$.

If $H[A]$ contained $T$, we could choose $r_i$ of these common neighbors for its $i$-th star $K_{1,r_i}$, using distinct vertices for distinct stars. Lemma~\ref{lemma2.6} would produce an $F$ in $H$, a contradiction. Therefore $H[A]$ is $T$-free.

For each $v\in A$, Lemma~\ref{lemma3.3} gives
\[
 \left|x_v-\frac1{\sqrt{2a}}\right|\le\|\mathbf x-\mathbf y\|=o(1),\qquad
 \max_{w\in V(H)\setminus A}x_w=o(1).
\]
Since $a$ is bounded, by Lemma~\ref{lemma3.3},
\[
 \frac{\sum_{u\in A}x_u}{a}=\frac{(1+o(1))\sqrt{a/2}}a=\frac{1+o(1)}{\sqrt{2a}}
\]
stays bounded away from zero. Thus for each $v\in A$, one has
\[
 \frac{ax_v}{\sum_{u\in A}x_u}=1+o(1),\qquad
 \frac{a\max_{w\in V(H)\setminus A}x_w}{\sum_{u\in A}x_u}=o(1).
\]
{In \eqref{eq:subset-bound} with $C=A$, the coefficient of $e(\bar A)$ is $1-o(1)>0$ for sufficiently large $h$. The degree-defect term is also nonnegative. Dropping these terms, using \eqref{eq:excess-lower}, and noting that $d_A(u)\le a-1=O_k(1)$ and $a x_u/\sum_{v\in A}x_v=1+o(1)$ uniformly on $A$, we obtain}
\[
 k-1-O_k(1/\lambda')\le\frac{(\lambda')^2-h}{\lambda'}\le
 \frac1{\sum_{u\in A}x_u}\sum_{u\in A}d_A(u)x_u=\frac{2e(A)}a+o(1).
\]
It follows that $2e(A)/a\ge k-1-o(1)$. Since $H[A]$ is
$T$-free, Lemma~\ref{lemma2.8} would give
\[
 \frac{2e(A)}a\le k-1-\frac{1}{k+1}
\]
if $H[A]\not\cong K_k$. The positive gap $1/(k+1)$ is independent
of $h$, contradicting the lower bound for all sufficiently large $h$.
Hence $H[A]\cong K_k$ and $a=k$.
\end{proof}

\begin{lemma}\label{lemma3.14}
The core $H$ is isomorphic to $S_{k,h}$.
\end{lemma}
\begin{proof}
Let $W=V(H)\setminus A$ and write $h=\binom{k}{2}+qk+r$, where $0\le r<k$. By Lemma~\ref{lemma3.13}, $a=k$ and $H[A]\cong K_k$. Thus $d_A(v)=k-1$ for every $v\in A$, and $e(A)=\binom{k}{2}$. Applying Lemma~\ref{lemma3.11} with $C=A$ and combining with \eqref{eq:residue-lower} gives
\[
 \left(1-\frac{2k\max_{w\in W}x_w}{\sum_{v\in A}x_v}\right)e(W)
 +\frac{\min_{u\in A}x_u}{\sum_{v\in A}x_v}
 \sum_{w\in W}d_A(w)\bigl(k-d_A(w)\bigr)\le\frac{r(k-r)}k.
\]
By Lemma~\ref{lemma3.3}, $x_u/\sum_{v\in A}x_v=(1+o(1))/k$ for all $u\in A$, and $\sum_{v\in A}x_v=(1+o(1))\sqrt{k/2}$, $\max_{w\in W}x_w=o(1)$. Thus both $k(\min_{u\in A}x_u)/\sum_{v\in A}x_v$ and the coefficient of $e(W)$ {in this inequality} tend to one. {Multiplying the inequality} by $k$ gives
\[
 (1-o(1))\left[ke(W)+\sum_{w\in W}d_A(w)(k-d_A(w))\right]\le r(k-r).
\]
Note that both $ke(W)+\sum_{w\in W}d_A(w)(k-d_A(w))$ and $r(k-r)$ are integers. Since $r(k-r)\le k^2/4$ and $k$ is fixed, {dividing the last inequality} by $1-o(1)$ increases its right-hand side by less than one for all sufficiently large $h$. Thus
\begin{equation}
 ke(W)+\sum_{w\in W}d_A(w)(k-d_A(w))\le r(k-r). \label{eq:integral-cost}
\end{equation}
On the other hand, counting the edges of $H$ inside $A$, inside $W$, and between $A$ and $W$ gives
\[
 e(W)+\sum_{w\in W}d_A(w)=h-\binom{k}{2}=qk+r.
\]
Call $w\in W$ \emph{partial} if $1\le d_A(w)\le k-1$.
Append $e(W)$ copies of $1$ to the list of degrees $d_A(w)$,
$w\in W$. All entries lie in $[0,k]$ and their sum is $qk+r$.
Set $D_*=\sum_{w\in W}d_A(w)(k-d_A(w))$. Each appended $1$
contributes $k-1$ to the sum in Lemma~\ref{lemma2.7}. Combining
that lemma with \eqref{eq:integral-cost} gives
\[
 ke(W)+D_*\le r(k-r)\le (k-1)e(W)+D_* .
\]
Subtracting yields $e(W)\le0$, so $e(W)=0$ and $D_*=r(k-r)$.
The equality case of Lemma~\ref{lemma2.7} now shows that at most
one vertex is partial.

Now {the same edge count} shows that there is no partial vertex when $r=0$, and there is exactly one partial vertex of degree $r$ into $A$ when $r>0$. Since $H$ has no isolated vertices, every other vertex of $W$ is adjacent to all of $A$. These vertices account for $h-\binom{k}{2}-r=qk$ edges, so there are exactly $q$ of them. This gives $H\cong S_{k,h}$.
\end{proof}

\begin{proof}[\bfseries Proof of Theorem~\ref{theorem1.6}]
{Lemma~\ref{lemma3.14} gives $H\cong S_{k,h}$. If $H$ were a proper subgraph of $G$, the strict part of Lemma~\ref{lemma3.2} would give $\lambda(H)>\lambda(S_{k,h})$, a contradiction. Hence $G=H\cong S_{k,m}$. Since $G$ was an arbitrary maximizer and Lemma~\ref{lemma3.1} establishes that $S_{k,m}$ is admissible, both the bound and its equality characterization follow.}
\end{proof}

\section{Subgraphs of disjoint odd wheels}\label{s4}

For a single forbidden graph, the fixed-size spectral problems for
cycles and theta graphs were studied by Li, Zhai and Shu~\cite{r10}
and Liu et al.~\cite{r13}. Li, Zhao and Zou~\cite{r9} treated fans,
friendship graphs and theta graphs. For disjoint unions, a single
criterion determines exactly which subgraphs of the forbidden graph
in Theorem~\ref{theorem1.6} have the same extremal graph. 

\ifdim\pagetotal>0.7\pagegoal\newpage\fi
\begin{corollary}\label{corollary4.1}
Let $s\ge2$ and $r_1,\ldots,r_s\ge2$ be fixed integers. Write
\[
 F=\bigcup_{i=1}^s W_{2r_i+1},\qquad
 k=\tau(F)-1=\sum_{i=1}^s(r_i+1)-1.
\]
{For sufficiently large $m$, if $F'$ is a subgraph of $F$, then} the following statements are equivalent.
\begin{enumerate}
 \item[\textup{(i)}] $\tau(F')=\tau(F)$.
 \item[\textup{(ii)}] $S_{k,m}$ is $F'$-free.
 \item[\textup{(iii)}] $S_{k,m}$ belongs to $\mathcal G(m,F')$ and every
 $G\in\mathcal G(m,F')$ satisfies
 \(
    \lambda(G)\le\lambda(S_{k,m}),
 \)
 with equality if and only if $G\cong S_{k,m}$.
\end{enumerate}
\end{corollary}

\begin{proof}Since \(F\) is fixed, we may assume that \(m\) is sufficiently large so that \(q\ge |V(F)|\).
{Fix sufficiently large $m$} and write $m=\binom{k}{2}+qk+r$ with $0\le r<k$. 
The graph $S_{k,m}$ contains a clique $A$ of order $k$ and an
independent set $B$ of order $q$ joined completely to $A$.
If $r>0$, then the additional vertex has all its $r$ neighbors in $A$.

\emph{Equivalence of \textup{(i)} and \textup{(ii)}.} 
{Since $A$ covers every edge of $S_{k,m}$, each subgraph of $S_{k,m}$ has a cover of size at most $|A|=k$. Thus $\tau(F')=k+1$ implies $S_{k,m}$ is $F'$-free. Conversely, since $F'$ is a subgraph of $F$, it holds that $\tau(F')\le\tau(F)=k+1$.} If $\tau(F')\ne k+1$, let $U$ be a minimum vertex cover of $F'$. Then $|U|\le k$ and $V(F')\setminus U$ is independent. Map $U$ { injectively} into $A$ and $V(F')\setminus U$ { injectively} into $B$. 
Edges within $U$ map to {edges within $A$}, and all other edges map to edges between $A$ and $B$. This gives
a copy of $F'$ in $S_{k,m}$, even if $F'$ has isolated vertices.

\emph{Implication \textup{(ii)} $\Rightarrow$ \textup{(iii)}.}
The graph $S_{k,m}$ has $m$ edges and no isolated vertices, so
\textup{(ii)} {shows $S_{k,m}\in\mathcal G(m,F')$}. Since every copy of $F$ in a graph contains
a copy of $F'$, we have
\[
 \mathcal G(m,F')\subseteq\mathcal G(m,F).
\]
By Theorem~\ref{theorem1.6}, \(S_{k,m}\) is the unique maximizer over \(\mathcal G(m,F)\). Since it belongs to \(\mathcal G(m,F')\), it is also the unique maximizer over this subclass.

\textup{(iii)} $\Rightarrow$ \textup{(ii)} is clear.
\end{proof}

{ Write $F=\bigcup_{i=1}^s W_{2r_i+1}$. Fix an embedding of $F'$ in $F$
and let $F'_i$ be its part in the $i$-th wheel, possibly empty or disconnected.
Since $\tau(F')=\sum_{i=1}^s\tau(F'_i)$ and $\tau(F'_i)\le r_i+1$, we have
\[
 \tau(F')=\tau(F)\quad\Longleftrightarrow\quad
 \tau(F'_i)=r_i+1\quad\text{for every }i.
\]
If \(\tau(F'_i)=r_i+1\), then \(F'_i\) must be a spanning subgraph of \(W_{2r_i+1}\) with no isolated vertices. Indeed, if a
vertex were absent from $F'_i$ or isolated in it, deleting it from the wheel
would leave $C_{2r_i}$ or $K_1\vee P_{2r_i-1}$, giving $\tau(F'_i)\le r_i$.

Fix $i\in\{1,\ldots,s\}$.} Denote the hub of $W_{2r_i+1}$ by $c$ and list the
rim vertices in cyclic order as $v_1,v_2,\ldots,v_{2r_i}$. The path
$v_1v_2\cdots v_{2r_i}$ together with $c$ and {all edges between $c$ and $\{v_1,v_2,\ldots, v_{2r_i}\}$} forms the fan $F_{2r_i+1}$. Recall that the friendship graph $F_{r_i,3}=K_1\vee r_iK_2$
consists of $r_i$ triangles sharing a common vertex. The possible choices for a subgraph $F'_i$ of $W_{2r_i+1}$ include
\[
 \begin{gathered}
 C_{2r_i+1},\qquad \theta_{1,2,2r_i-1},\qquad F_{r_i,3},\qquad
 \theta_{1,p_i,q_i},\qquad F_{2r_i+1},\\
 3\le p_i\le q_i,\qquad p_i+q_i=2r_i+1
 \quad\text{for the fourth choice only}.
 \end{gathered}
\]
The fourth choice requires $r_i\ge3$. We check both the embeddings
{ of these graphs} and { their vertex-cover numbers}.

\emph{Odd cycles.}
The edges of $cv_1v_2\cdots v_{2r_i}c$ form a cycle of order $2r_i+1$.
Each vertex covers only two cycle edges, so a cover needs at least
$r_i+1$ vertices. The set $\{c,v_2,v_4,\ldots,v_{2r_i}\}$ is such a cover.

\emph{The two theta families.}
Take $2\le p\le q$ with $p+q=2r_i+1$. The three paths
\[
 cv_p,\qquad cv_1v_2\cdots v_p,\qquad
 cv_{2r_i}v_{2r_i-1}\cdots v_p
\]
have the same two endpoints, pairwise disjoint interiors and respective
lengths $1,p,2r_i-p+1=q$. They lie in the fan. The last two paths form
a spanning odd cycle. It follows that
\[
 r_i+1=\tau(C_{2r_i+1})\le\tau(\theta_{1,p,q})
       \le\tau(W_{2r_i+1})=r_i+1.
\]
Taking $p=2$ gives the second choice. Taking $p=p_i\ge3$ gives
the fourth.

\emph{Friendship graphs and fans.}
The $r_i$ disjoint edges $v_{2j-1}v_{2j}$, $1\le j\le r_i$, together
with the hub $c$ and all edges between $c$ and $\{v_1,v_2,\ldots, v_{2r_i}\}$ give a copy of $F_{r_i,3}$ in $F_{2r_i+1}$.
A cover containing $c$ must cover each of these $r_i$ edges, and taking
$c$ and one endpoint of each of these $r_i$ { edges} suffices. A cover that does not contain $c$
must contain all $2r_i$ rim vertices. Thus
\[
 r_i+1=\tau(F_{r_i,3})\le\tau(F_{2r_i+1})
       \le\tau(W_{2r_i+1})=r_i+1.
\]
Here $\tau(W_{2r_i+1})=r_i+1$ follows from the cover calculation in
Lemma~\ref{lemma3.1}.

Choosing the same type in every wheel gives the five families of
disjoint unions. Mixed choices yield further examples. For instance,
$C_5\cup F_{3,3}$ is a subgraph of $W_5\cup W_7$ with cover number
$3+4=7$. For every sufficiently large $m$, its unique maximizing
graph in $\mathcal G(m,C_5\cup F_{3,3})$ is therefore $S_{6,m}$.

\section*{Statements and Declarations}

\noindent\textbf{Funding}
Shuchao Li was supported by the National Natural Science Foundation of China (Grant Nos. 12571365, 121971190). Yuantian Yu was supported by the Early-Career Talent Training Fund of Jiangxi Province (Grant No. 20262BEJ730309) and the Doctoral Research Startup Fund of East China University of Technology (Grant No. DHBK2026038).\vspace{2mm}

\noindent\textbf{Competing interests}
The authors declare that they have no competing interests.\vspace{2mm}

\noindent\textbf{Data availability}
No data were generated or analysed during the current study.

\vspace{2mm}

\begin{thebibliography}{99}
\small \setlength{\itemsep}{-.8mm}
\bibitem{r1} B. Bollob\'as, \emph{Modern Graph Theory}, Springer Science and Business Media, 1998.
\bibitem{r2} R.A. Brualdi, A.J. Hoffman, \emph{On the spectral radius of $(0,1)$-matrices}, Linear Algebra Appl. 65 (1985) 133--146.
\bibitem{r3} H.H. Chen, J. Gao, S.C. Li, \emph{The edge spectral extremal problem for odd wheels in nonzero residue classes}, arXiv:2609.13666v3.
\bibitem{r4} L.F. Fang, H.Q. Lin, M.Q. Zhai, \emph{{Edge-spectral supersaturation} for tripartite color-critical graphs}, arXiv:2608.04485, 2026.
\bibitem{r5} L.F. Fang, M.Q. Zhai, Y.H. Zhang, \emph{The Brualdi-Hoffman-Tur\'an problem for odd wheels: Resolving a conjecture of Yu, Li and Peng}, arXiv:2608.16127{v2}.
\bibitem{r6} J. Gao, X.L. Li, \emph{Spectral radius of graphs of given size with {a forbidden} fan graph $F_6$}, Discrete Math. 349 (2) (2026) 114695.
\bibitem{r06} J. Gao, S.C. Li, Y.T. Yu, \emph{The edge-spectral Tur\'an problem for vertex-disjoint fans of prescribed orders}, manuscript.
\bibitem{r7} C. Godsil, G. Royle, \emph{Algebraic Graph Theory}, vol. 207 of Graduate Texts in Mathematics, Springer-Verlag, New York, 2001.
\bibitem{r8} R.A. Horn, C.R. Johnson, \emph{Matrix Analysis}, 2nd ed., Cambridge University Press, Cambridge, 2012.
\bibitem{r9} S.C. Li, S.S. Zhao, L.T. Zou, \emph{Spectral extrema of graphs with fixed size: Forbidden a fan graph, a friendship graph, or a theta graph}, J. Graph Theory, 110 (4) (2025) {483--495}.
\bibitem{r10} X. Li, M.Q. Zhai, J.L. Shu, \emph{A Brualdi-Hoffman-Tur\'an problem on cycles}, European J. Combin. 120 (2024) 103966.
\bibitem{r11} Y.T. Li, H. Liu, S.T. Zhang, \emph{An edge-spectral Erd\H{o}s--Stone--Simonovits theorem and its stability}, arXiv:2508.15271.
{\bibitem{r12} B. Lidick\'y, H. Liu, C. Palmer, \emph{On the Tur\'an number of forests}, Electron. J. Combin. 20 (2) (2013) \#P62.\par}

\bibitem{r13} C. Liu, J.P. Li, S.C. Li, Y.T. Yu, \emph{A Brualdi-Hoffman-Tur\'an problem on theta graph}, Adv. in Appl. Math. 173 (2026) Paper No. 10300{0}.
\bibitem{r14} Z.Z. Lou, L. Lu, X.Y. Huang, \emph{Spectral radius of graphs with given size and odd girth}, Electron. J. Combin. 31 (1) (2024) \#1.58.
\bibitem{r23} Y. Luo, Z.Y. Ni, Y.X. Dong, \emph{Spectral extremal graphs for disjoint odd wheels}, Linear Algebra Appl. 710 (2025) 243--266.
\bibitem{r15} V. Nikiforov, \emph{More spectral bounds on the clique and independence numbers}, J. Combin. Theory Ser. B 99 (6) (2009) 819--826.
\bibitem{r16} E. Nosal, \emph{Eigenvalues of Graphs} (Master's thesis), University of Calgary, 1970.
\bibitem{r17} P. Rowlinson, \emph{On the maximal index of graphs with a prescribed number of edges}, Linear Algebra Appl. 110 (1988) 43--53.
\bibitem{r18} W.T. Sun, S.C. Li, W. Wei, \emph{Extensions on spectral extrema of $C_5/C_6$-free graphs with given size}, Discrete Math. 346 (12) (2023) 113591.
\bibitem{r24} C.Q. Xiao, O. Zamora, \emph{A note on the Tur\'an number of disjoint union of wheels}, Discrete Math. 344 (11) (2021) 112570.
\bibitem{r19} L.J. Yu, Y.T. Li, Y.J. Peng, \emph{Spectral extremal graphs for fan graphs}, Discrete Math. 348 (5) (2025) 114391.
\bibitem{r20} Y.T. Yu, H.H. Zhang, M.J. Zhang, \emph{A survey of edge-spectral-Tur\'an type problems in spectral graph theory: Results, conjectures and open problems}, Discrete Appl. Math. 395 (2026) 210--221.
\bibitem{r21} M.Q. Zhai, H.Q. Lin, J.L. Shu, \emph{Spectral extrema of graphs with fixed size: cycles and complete bipartite graphs}, Eur. J. Comb. 95 (2021) 103322.
\bibitem{r25} W.Q. Zhang, \emph{Extremal graphs for disjoint union of vertex-critical graphs}, Discrete Math. 349 (4) (2026) 114973.
\bibitem{r22} Y.T. Zhang, L.G. Wang, \emph{On the spectral radius of graphs without a gem}, Discrete Math. 347 (11) (2024) 114171.
\end{thebibliography}
\end{document}